\documentclass{amsart}
\usepackage{amsmath}  % must come before asthm, not after 
\usepackage{amsthm}  
\usepackage{amsfonts}
\usepackage[section]{placeins}
\usepackage{comment}
\usepackage{lineno}
\usepackage{longtable}
\usepackage{array}
\newtheorem{theorem}{Theorem}
\newtheorem{lemma}[theorem]{Lemma}
\newtheorem{proposition}[theorem]{Proposition}
\numberwithin{theorem}{section} 
\newtheorem{corollary}[theorem]{Corollary}
\theoremstyle{definition} 
\newtheorem{definition}[theorem]{Definition}
\theoremstyle{remark} 
\newtheorem*{remark}{Remark}

\newtheorem*{postulate}{Postulate}

\newcounter{lemmacounter}
\usepackage{graphicx}
\usepackage{color}
\usepackage{amssymb}
\usepackage{listings}
\usepackage[colorlinks=true,linkcolor=blue,citecolor=blue,urlcolor=blue]{hyperref}   % makes links work
\usepackage[section]{placeins}	
\usepackage{floatrow}
\usepackage{caption}
\usepackage{alltt}
\usepackage{comment}
\usepackage[greek,english]{babel}
\usepackage[utf8]{inputenc}
\def\imp{\rightarrow}

\def\B{{\bf B}}   % strict betweenness
\def\R{{\mathbb R}}

\title{ {E}uclid's circles: \\
the case of the missing axiom}        
\author{Michael Beeson}
\address{ Michael Beeson\\
         San Jos\'e State University (Professor Emeritus) \\
         University of California at Santa Cruz (research associate)
        {\tt profbeeson@gmail.com}
       }        
\date{\today}

\begin{document}

\begin{abstract}In 2024, Euclid's Book~I, supplemented
by continuity axioms suggested in the nineteenth century, was 
successfully computer-checked for correctness.  It came
as a surprise in 2024 that Euclid Book~I has a model in which 
``circles'' are spheres, while lines are still lines.  
Then in 2025 it came as a second surprise that this model 
fails at Book~III,  where Euclid's theory of circles must
be two-dimensional.  To bring Book~III up to modern
standards of rigor, we have to add a dimensionality axiom.
One that seems to fit Euclid's style is:  the diagonals of 
a quadrilateral inscribed in a circle must meet.  We show
that this suffices to prove all 
the fundamental two-dimensional
principles introduced in the nineteenth century.  We 
have completed the formalization of the entirety of Book~III
and Book~IV with the same axiom system.
\end{abstract}

\maketitle

\begin{quotation}
\centering
{\em In all the world there is nothing so curious \\
and so interesting and so beautiful as truth.}
\smallskip

--Hercule Poirot%
\footnote{in Agatha Christie's {\em Three Act Tragedy} (1934)}
\end{quotation}

\smallskip

\tableofcontents

\section{Introduction}
In \cite{beeson2019},  there is a report on a computer-checked formalization
of Euclid Book~I.  What was learned from that formalization is discussed
in ordinary mathematical language in \cite{beeson2022}.  There has 
been a long parade of critics and improvers of Euclid in the millennia
since he wrote; the precision of computer proof-checking inspired us to 
claim to be the ``last elephant''  in that parade.  But Book~I is only 
the beginning of Euclid.   Circles are barely mentioned in Book~I.
Euclid's theory of circles is given in Books~III and IV. 
 Euclid Book~III contains the basic properties of circles;
Book~IV contains theorems that involve constructing circles.   We thought
it worthwhile to extend the formalization to Euclid's theory of circles.%
\footnote{In case the reader is wondering about Book~II:
Propositions ~II.5, II.6, and II.11 are used in Book~IV, so we did formalize those propositions,
as discussed in Section~\ref{section:BookII}.
}  
That formalization is now complete; the formal proofs can be found at \cite{EuclidProofs}.%
\footnote{Remarks on the formalization itself, as opposed to the mathematics, are given in an Appendix.}

\begin{figure}[ht]
\centering
\includegraphics[ width=0.5\textwidth]{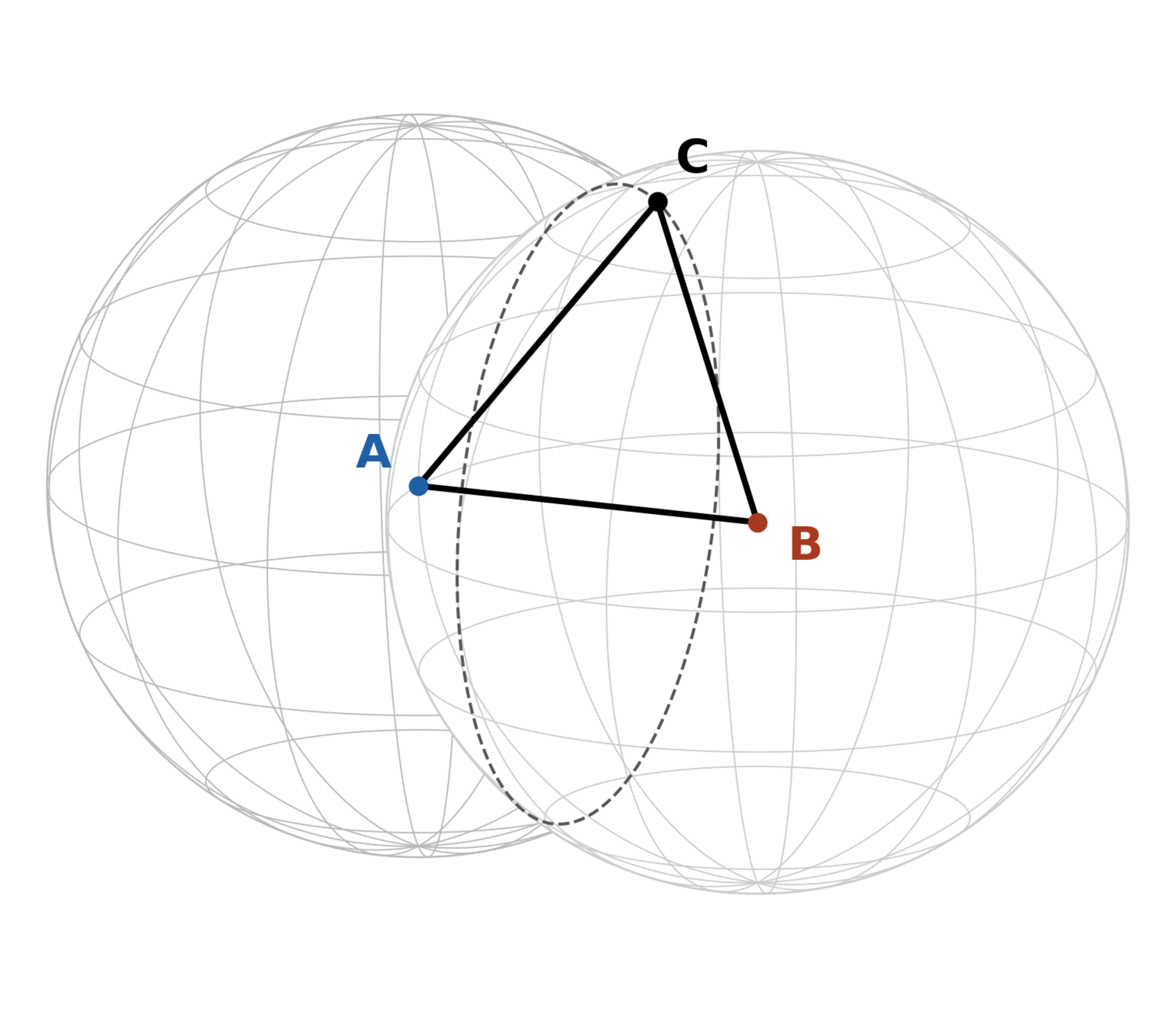}
\caption{We can interpret circles as spheres.}
\label{figure:3d}
\end{figure}

One of the things we learned from the formalization of Book~I is that 
Book~I works very well
if we interpret ``circles'' as spheres and ``points'' as 
points in three-dimensional space.   Figure~\ref{figure:3d}
illustrates how Prop.~I.1 works in this interpretation. 

The question at issue here is:  is Euclidean geometry meant to be two-dimensional?  One may answer,
yes, because all the diagrams are shown in a plane, and all the theorems make sense in a plane.
One may also answer, no, because there is no axiom that implies all the points lie in the same plane,
and indeed, there is an interpretation of Book~I in which the points can be any points in 
three-dimensional space, and the circles are spheres.
It seems that nobody noticed this interpretation before the computer proof-checking of 
Euclid; everyone assumed from the diagrams that all the points are in a plane, despite the absence
of any axiom to guarantee it.   The commentaries in Heath \cite{euclid1956} on Book~III make that apparent.

\begin{figure}
\centering
\includegraphics[width=0.4\textwidth]{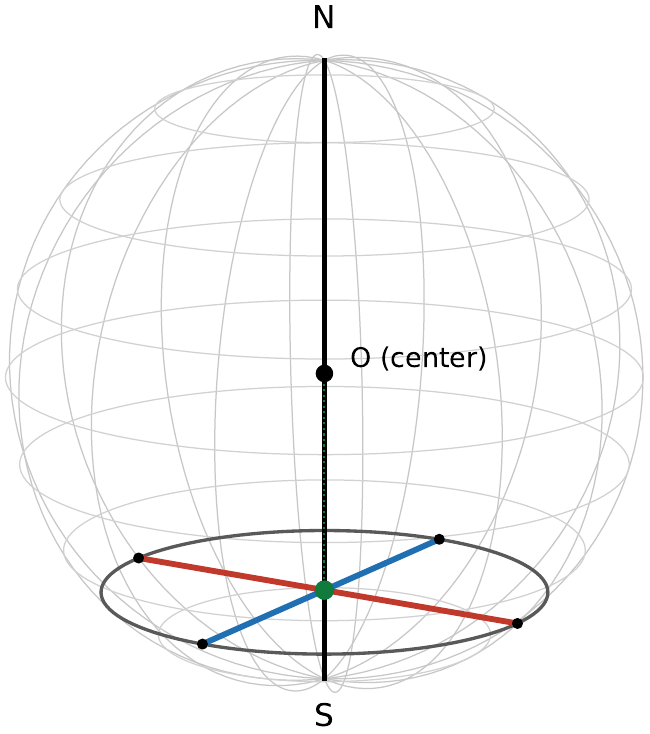}
\caption{Prop.~III.4 fails in three-space}
\label{figure:latitude}
\end{figure}

We began to formalize Book~III using the axiom system that we used for Book~I.  But it turns out
that Book~III, unlike Book~I, is unequivocally two-dimensional.  Already Prop.~III.4 fails in the 
three-dimensional interpretation:  that proposition says that if two chords of a circle bisect each 
other, the meeting point is the center of the circle.  That fails if the ``circle'' is a sphere,
and the chords lie on a circle of latitude that is not the equator.  See Figure~\ref{figure:latitude}.

Continuing three more propositions into Book~III, we find that Prop.~III.7 is exactly
the property that Tarski took for his axiom of two-dimensionality:  You cannot have three points,
each of which is equidistant from two given points.%
\footnote{Euclid did not put it exactly that way, but 
we show in detail later in this paper that his proposition contains that assertion.
}

Of course then these propositions cannot be proved in the axiom system we used for Book~I.
 So Euclid's geometry is two-dimensional
after all--but not until Book III.
Therefore, we had to add a new axiom to the system we used
to formalize Book~I.  That is the ``missing axiom'' of the title
of this paper.   It wouldn't seem ``in the spirit of Euclid''
just to assume Prop.~III.7  as an axiom, even though
Tarski found it to be suitable.  

\begin{figure}[ht]
\centering
\includegraphics{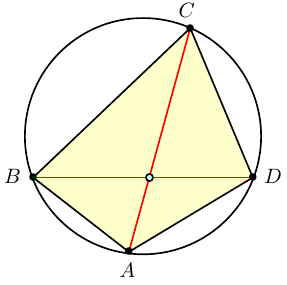}
\caption{Axiom {\tt cyclicquad}.  The diagonals of a cyclic quadrilateral must cross.}
\label{figure:cyclicquad}
\end{figure}

Euclid left us just one clue: his definition of {\em circle}.   
The definition of {\em circle} given in Book~I is,
``A {\em circle} is a plane figure contained by one line such that all
the straight lines falling upon it from one point among those lying within the 
figure are equal to one another.''   (The ``line'' here is the circumference.%
\footnote{Euclid's lines are always finite; so if a line ``falls upon'' the circle,
and ``lies within'' it,  and is ``from one point'',  it is a line from the 
center to the circle;  that these lines are equal did not mean to Euclid that
their length was the same real number, as Euclid did not measure lengths.
Equality is not defined, but it probably was thought of as superposition, one
line could be moved to coincide with the other.
})
What we want to call attention to here is the {\em plane figure} part. 
Euclid never defined either {\em planar} or {\em figure}, nor did he mention {\em planar figure}
in any axiom or proposition.
It was just mentioned in passing, but we take it as a clue to find the 
missing axiom.
We considered several 
candidates for the new axiom, and in the end we picked the one shown in Figure~\ref{figure:cyclicquad}.
The word ``cyclic'' means ``inscribed in a circle.''
The crossing of the diagonals expresses that the four points
are coplanar, so this axiom seems to be very close in spirit 
to Euclid's {\em circles are plane figures}.

Having formulated that axiom, there are still difficulties in 
putting it to use.  Euclid has organized his material by 
making Book~III about {\em properties of circle}, and Book~IV
about {\em constructions of circles}.  The fundamental theorem
about circles is that given any triangle (three non-collinear points),
we can construct a circle passing through those three points.
That occurs only in Book IV, as IV.5.
The problem with this organization is that,  in order to use
the principle that the diagonals cross, we must have the 
ability to construct some circles.   Therefore,  to 
put Book~III right using the new axiom, we have to prove
IV.5  early,  near the beginning of Book~III.%
\footnote{Logically, that is not a problem, as it can 
be proved using only Book~I.  The proof, with gaps filled,
is given in an Appendix here.}

Following Euclid's example, geometry was two-dimensional until, and during 
most of,  the nineteenth century.  For example,  Pasch's axiom, that a line passing 
through one side of a triangle will meet another side,  is not true in 
three dimensions.   So it can be regarded as a ``planarity axiom''  as well as a
``continuity axiom'', about there not being gaps in the triangle.%
\footnote{Any reader who is not already familiar with the nineteenth-century
principles mentioned here can find them explained more fully below.}
 Ten years later,  Peano formulated ``inner Pasch'' and 
``outer Pasch'',  which are versions of Pasch that work even if space is 
three dimensional, by requiring witnesses that the line and triangle are coplanar.
Therefore they are {\em only} about continuity, not planarity.   
Later came other notions closely related to dimensionality, such as the 
``plane separation principle'' (that a line divides a plane into two ``sides'').
We verify below that several of these nineteenth-century principles are 
equivalent to {\tt cyclicquad},  so we did have some choice about the ``missing axiom.''
And because they are all equivalent, the choice did not matter mathematically;
but we feel that esthetically, {\tt cyclicquad} is closest to Euclid.   The proofs
of equivalence require constructing circles, so they need Prop.~IV.5. 
Section~\ref{section:planarity} presents a summary of these principles and the proofs
of their equivalence.

At this point the plan of this paper should become clear to the reader:   
\begin{itemize}
\item Add {\tt cyclicquad} as a new postulate.
\item Verify formally the equivalences with other possible ``missing axioms''.
\item Proceed to formalize the rest of Book~III and Book~IV.  
\end{itemize}
Every theorem in this paper has been checked by computer, in the proof-checking
system used for Book~I in \cite{beeson2019}; see Appendices~3 and~4.  These proofs have also been 
exported to Lean.   The paper itself is not about the 
formalization, it is about geometry and Euclid; the formalization is just a tool to check correctness.

In the twenty-first century,  it cannot be assumed that every reader is familiar 
with Euclid.  The author hopes that readers will be enticed to read Euclid.  
Here is what you will find in Book~I-IV.  Book~I is about lines and triangles,
and culminates in Euclid's version of the Pythagorean theorem, in which it is shown
geometrically that the square on the hypotenuse is equal, in Euclid's cut-and-paste sense, 
to the two squares on the sides.   Book~II is about ``equal figures'',  which is an 
undefined concept in Euclid, but in practice means dissecting into congruent pieces.%
\footnote{The Greeks did not have algebra; instead of algebra, they used the 
methods of Euclid Book~II, as explained at \cite[p.~379]{heath-vol1}.
}
The culmination is that every rectlinear figure is equal to some square.
Books~III and~IV are about circles: Book~III is about properties of given circles,
and Book~IV is about constructing them.  Book~III culminates in the theorem that 
an angle contained in a semicircle is a right angle.  Book~IV culminates in the 
ruler-and-compass construction of a pentagon.

{\em History}. The  attribution of these theorems and their proofs 
to the original author is difficult, because we have only  written materials from
authors writing centuries later.  For example, in \cite[p.~131]{heath-vol1}, Heath
tells us that Diogenes Laertius says that Thales (c.~624--546 BCE) was the 
first to inscribe a right-angled triangle in a circle, and sacrificed an ox. But
the matter was already in doubt when Diogenes was writing, since he
adds that others credit Pythagoras with it.  Since Aristotle explains why the angle
in a semicircle is right in his {\em Metaphysics}, it was certainly known before Euclid.
The Pythagorean Theorem has roots at least as far back as 1800 BCE Babylonia, but
Proclus says the proof in I.47 is Euclid's.  

The construction of a regular pentagon must have preceded the construction of the 
dodecahedron, since the faces of the dodecahedron are pentagons.
A scholium to Euclid Book~XIII credits three of the five ``Platonic figures'' to the
Pythagoreans: the cube, the tetrahedron, and the dodecahedron.%
\footnote{A scholium is a note written in the margin of a manuscript by an ancient or
Byzantine reader or commentator. Greek manuscripts of Euclid carry many of them. Most are
anonymous and of uncertain date, anywhere from late antiquity to the Byzantine period.
Heiberg printed the Euclid scholia in volume V of his edition.
Heath discusses this one in his historical note to Book~XIII \cite[vol.~3, p.~438]{euclid1956}.
}
The same scholium credits the other two, the octahedron and the icosahedron, to 
Theaetetus (c.~417--369 BCE), to whom the theory in Euclid Book~XIII is usually
attributed.  But the construction of the pentagon in Euclid Book~IV is not the one 
the author learned at age 15---that construction is due to Ptolemy, and can be found 
in \cite[p.~14]{ptolemy1952},  where Ptolemy cites Euclid.  Ptolemy used these
methods to construct his ``table of chords'', which was the Greek equivalent of modern
trigonometry, and served as the foundation for his astronomy.%
\footnote{We can see here the intellectual chain from Euclid to Ptolemy to orbit 
calculation, which continued through Kepler and Newton and JPL to modern orbital mechanics.}
The reader interested in the history of Euclid could start with \cite{heath-vol1},
and could also follow the trail of footnotes in \cite{beeson2022}.

\section{What did not go smoothly}

 Already the first two propositions
of Book~III have been the subject of criticism and arguments for 
centuries, as the commentaries in Heath \cite{euclid1956} document.
Like Book~I,  Book~III has gaps, omissions, missing cases, and some 
out-and-out errors.  
We view those problems as minor flaws that do not impact the overall 
logical structure of Euclid.

One of the more glaring problems is the fact that 
Euclid's proof of IV.5  is defective.  Recall that proposition is
the construction of a circle through three given non-collinear points.
 Euclid wants to 
construct the center as the intersection of the perpendicular
bisectors of the sides.  There are two separate problems:
we need to construct perpendicular bisectors in the same plane;
and even after that, there are problems in proving they meet.
Euclid's proof never uses the parallel postulate, and since
Bolyai, we have known that we must use it to prove IV.5.
Although this defect in Euclid's proof has long been known, the 
repairs suggested in Heath's commentary are also incorrect.

In order not to obscure the main thrust of this paper, which 
is about planarity in Euclid,  we present a correct proof of IV.5
in Appendix 1.  Another appendix presents a proof of Euclid's original
version of the parallel postulate, from the points-only formulation 
we used in Book~I.
Nothing in these appendices has anything
to do with the missing axiom:  the corrected
proposition IV.5 works to construct a sphere through three non-collinear 
points in space, with the center lying in the plane of the three points.
Although we need IV.5, and it is a very fundamental theorem, 
correcting its proof is a distraction from the issues of planarity.
That is why it is relegated to an Appendix.

\section{Planarity in the definition of parallel lines}

Are the first four books of Euclid about plane geometry?  As we already 
mentioned,  there is a case for each answer, yes or no:  Yes, in the sense that the 
diagrams for all the theorems belong in a plane.  No, in the sense that 
nowhere does Euclid assume explicitly that all points lie
in one plane.  Indeed, in later books Euclid develops geometry in three 
dimensions, and wants to use the results of the first books in {\em any plane}.
Later, Tarski introduced ``dimension axioms.'' For example,
to say that the dimension of space is at most 2, we would say that whenever
$A,B,C$ are noncollinear and $AP=BP=CP$ and $AQ=BQ=CQ$, then $P=Q$.  Euclid
had no such axiom.  

It might seem that Euclid {\em purposely} did not have a dimension axiom; for if 
he had intended to assume ``all points lie in one plane'',  he would not have
troubled to define {\em parallel lines} to be lines that do not meet
{\em and lie in the same plane}.  Clearly the possibility was left open that
there may be lines that do not lie in the same plane.  
Euclid defined parallel lines to be lines in the same plane that do not meet,
but he never defined ``in the same plane.''  
 We therefore had to 
put something into the definition of {\em parallel} corresponding
to ``coplanarity.''   One possible way of doing that 
uses  Tarski's notions of 
same side and opposite side: Distinct points $A,B,C,D$ are coplanar if 
$C$ and $D$ are on the same side of $AB$, or $C$ and $D$ are on 
opposite sides of $AB$.  We did not make this definition,
for the following reason.  
With that definition,  it is a bit complicated to prove 
``parallel'' is a symmetric relation, i.e.,  $AB$ is parallel to $CD$
if and only if $CD$ is parallel to $AB$.  But Euclid thinks that is 
so obvious as not to require justification.  We therefore considered
that we should supply a definition of ``parallel'' for which symmetry
is obvious.  Therefore,   
in \cite{beeson2019}
and \cite{beeson2020}, we defined ``parallel'', 
by requiring that 
parallel lines do not meet, but do contain the vertices of a quadrilateral whose diagonals
meet.  We did not define ``coplanarity'' directly in our work on formalizing
Book~I, but this definition of parallel amounts to defining four distinct points to 
be coplanar if (one pair of) diagonals meet.  We now make that explicit:
\smallskip

{\em Cross} and {\em meet}. We use the words ``cross'' and ``meet'' as follows:
\begin{definition} \label{definition:meetsandcross}
$AB$ {\em crosses} $CD$ if there is a point $M$ between $A$ and $B$ that
lies between $C$ and $D$. 

 $AB$ {\em meets} $CD$  means that there is 
a point $M$ that is collinear with $AB$ and also collinear with $CD$.
\end{definition}

Thus ``cross'' implies ``meet'', but not conversely.  If we want to 
require that $M$ is between $A$ and $B$ but we do not want to require it to be
between $C$ and $D$, but only collinear with $CD$,
that has to be spelled out, e.g. by ``$AB$ meets $CD$ at a point between $A$ and $B$.''
The definition allows a line to cross itself or a collinear line, so lemmas that
need to rule that out must do so explicitly.
\smallskip 

\begin{definition} \label{definition:coplanar} Four points $ABCD$ are {\em coplanar} if
$AB$ meets $CD$ or $AC$ meets $BD$ or $AD$ meets $BC$.  
\end{definition}

The points need not be distinct.  Any three points are coplanar.
\smallskip

{\em Diagonals of a parallelogram}.  
Euclid never defines the word {\em parallelogram}.  When the concept comes up in I.34, it is clear
that the omitted definition is that a parallelogram is a quadrilateral whose opposite sides are parallel.
That proposition proves the opposite sides and angles are equal, but Euclid never proves that the 
diagonals meet.  How exactly shall we formulate that theorem?  The hypothesis should be that
$AB$ and $CD$ are parallel.  But are the diagonals $AC$ and $BD$, or are they $AD$ and $BC$?
Euclid very seldom used a logical ``or'';  not in the conclusion of a theorem, nor in the hypotheses;
and there is never an explicit argument by cases.%
\footnote{The troublesome Prop.~IV.5 is a rare exception.}
  Typically he just proves one case.  This limitation
may account for not proving the diagonals of a parallelogram meet; but it is more easily accounted 
for on the grounds that generally, Euclid did not prove that lines intersect, but took that on the 
evidence of the diagram.   In our formalization, we formulated it this way:

\begin{lemma}[Diagonals of a parallelogram meet] \label{lemma:PGhelper} If $AB$ is parallel to $CD$, and $A$ and $D$ are on opposite
sides of $BC$, then $AD$ crosses $BC$.
\end{lemma}

We give only some remarks about the proof.  
The hypothesis about opposite sides means that there is a point $X$ collinear with $BC$ 
that is between $A$ and $D$.  It has to be shown that $X$ is actually between $B$ and $C$.  That
is done by cases, ruling out the other possible positions of $X$ on line $BC$, and using outer Pasch
to do the ruling-out.   This is a proof not at all in Euclid's style, because of the disjunctions,
exhaustive cases, and use of Pasch.  It is a perfect example of difficulties in justifying a diagram
by means of rigorous logical reasoning.  

Once having proved that the diagonals of a parallelogram meet, it is relatively easy to prove
that the diagonals bisect each other; it must have been known to the Greeks, but Euclid omits it
along with the definition of parallelogram.  
 We formalized the proof ({\tt diagonalsbisect}), because we need
that result in the proof of Theorem~\ref{theorem:EuclidOriginal}, and again in Prop.~IV.8 and Prop.~IV.9.

\section{Dimensional Ambiguity in Euclid Book~I}

Euclid's I.12 calls for dropping a perpendicular from $C$ to line $AB$
by drawing a circle with center $C$ that will cut $AB$ in two points.
If we think of circles as plane figures, then Euclid's proof of I.12
has a problem: given line $AB$ and point $C$ not on the line, and point $D$
on the other side of $AB$ from $C$, there will be
many circles with center $C$, most of which do not meet line $AB$ at all,
because they do not lie in the plane $CAB$.
To prove I.12, we  will need 
to draw a circle with center $C$ in the plane determined by the three points
$A$, $B$, and $C$.  And how shall we justify that?  Postulate 3 
says we can ``describe a circle with any given center and radius.''
But without a dimension axiom, if circles are to be plane figures, 
we must be able to describe a circle with any given center and radius,
and {\em in any given plane} passing through the center.  Clearly it is 
impossible to follow Euclid verbatim on this matter.  If Euclid
omitted a dimension axiom on purpose, then he should have given us a 
Postulate~3 strong enough to provide for the construction of a circle with a given center 
and passing through a given point and 
{\em lying in a given plane}.   In our formalization of Book~I, we
did not encounter a difficulty with I.12, because we appealed to 
line-circle continuity in the form, a line through a point inside 
a circle meets that circle twice.  That works perfectly well in
three-space if ``circles'' are spheres.

In Book~I, circles were used only three times. These 
three applications are not sensitive to the issue of whether circles
are planar figures or not.   Euclid never appeals to the ``plane figure''
part of his definition of a circle, and it is not just because he 
omitted the reference where it was needed.  One can read Book~I while
imagining that space is three-dimensional and ``circles'' are actually 
spheres.  It is this ambiguity that allowed us to formalize Book~I 
without either adding a dimension axiom,  or strengthening Euclid's
Postulate~3,  or specifying somehow that circles lie in a plane.  
Euclid's proofs did not require us to be more specific, and Euclid 
himself was not more specific.

 To put the matter another way:  the theory of \cite{beeson2019}
has a model in which points are members of $\R^3$ and circles are spheres;
and it has a model in which points are members of $\R^2$ and circles 
are plane figures.  We now point out that it does {\em not}
 have a model in which 
points are members of $\R^3$ and circles are plane figures.  There is
more than one reason for that.  One 
reason 
 is that the definition of incidence for circles requires that
every point $P$ with $CP = AP$ lies on the circle of center $C$
that passes through $A$; and if space is three-dimensional,
then there are four such points that do not lie in a plane.
A second reason is that with space three-dimensional and circles planar,
both line-circle and circle-circle continuity fail: you can have a line 
through the center of a circle that does not touch the circle, and you 
can have two linked circles that do not meet.

\section{Reviewing the missing axioms in Book~I} Lines
(which in Euclid always are finite lines) are mentioned 
by their endpoints, as ``line $AB$''.  Similarly,
 Euclid never uses a single letter
to name a circle.   He always uses ``circle $ABC$''.  Often $A$
and $B$ are two points already constructed or given,  and point $C$
is conjured into existence by the act of naming the circle.  This
technique can be seen already in Prop.~I.1,  which constructs an 
equilateral triangle.  From the viewpoint of the nineteenth and 
twentieth centuries, this technique papers over the lack of an axiom
that is necessary to prove the existence of
the required intersection points of two circles.  Similarly,  Euclid
produces required intersection points of lines with other lines or  circles with the 
words, ``$AB$ is drawn through to $C$'',  for example in Propositions~I.16, I.20, I.44, III.1, and III.2.

Axioms providing for the required intersection points of lines and 
circles, and of circles and circles,  were introduced
in the nineteenth century.  These are special cases of 
``continuity axioms'', which are more generally axioms that prevent
``gaps'' in lines where they visually should intersect. 
In \cite{beeson2019},  some various possible forms of these
axioms are discussed, and eventually two were adopted as axioms:
{\em line-circle} and {\em circle-circle}.%
\footnote{Both axioms seem needed to justify Euclid's introduction of 
certain points, so both axioms were introduced as axioms in \cite{beeson2019},
even though in modern times it is known that each axiom can prove the 
other, so logically one is sufficient. The equivalence proofs (due to Gupta \cite{gupta1965})
are lengthy, and not in Euclid's style.}  

The line-circle axiom says that 
if a line $AB$ contains a point $B$ inside circle $K$, then that line
 crosses circle $K$ in two points $X$ and $Y$
with $B$ between $X$ and $Y$, and $B$ between $A$ and $Y$.
 This axiom is used in Prop.~I.12 
to construct ``dropped perpendiculars,''  but nowhere else in Book~I.

The circle-circle axiom says that if each of two circles has a point
inside the other circle,  then the two circles meet; and moreover,
if $P$ is any given point, there is an intersection point of the two 
circles on the opposite side from $P$ of the line joining the centers
of the circles.   This axiom is used in Prop.~I.1 to construct an 
equilateral triangle on a given side of a given segment, and again 
in Prop.~I.22 to construct a triangle with three given sides on 
a given side of a given line.  These three propositions (1, 12, and 22)
are the only uses of circles in Book~I.  

 The need
for continuity axioms was not apparent in Euclid's time, but was perceived
only in the nineteenth century, following Dedekind, Cantor, and Weierstrass.
Continuity issues are not new and will be discussed here only as they bear
on dimensionality issues.  

Another thing missing in Book~I is a definition of ``same side'' and ``opposite sides.''
Euclid does mention the concepts, but not having given a definition, does not make
serious use of them.  In our formalization of Book~I, we used Tarski's definitions, and 
we were able to formulate and prove Euclid's theorems in a natural way, without assuming
a new axiom such as {\tt twosides}, which says that if $P$ and $Q$ are each not collinear
with $AB$, then $P$ and $Q$ are either on the same side of $AB$ or on opposite sides.  
This principle, fundamental though it is, definitely implies space is two-dimensional, 
and therefore it is not provable in the system we used for Book~I.  Euclid's theorem
about perpendiculars asserts that we can construct a perpendicular $EF$ to line $AB$ at a 
point $E$ on that line ``on a given side of $AB$''.   Euclid just leaves unjustified the 
existence of the points for which we need Tarski's definition of ``same side.''  In our 
formalization of that proposition in Book~I, all we had to add to Euclid was Tarski's definition.

In short:  the ``missing axioms'' in Book~I were about {\em continuity}: lines through a point
inside a circle should meet the circle (twice) and circles that visually ``should'' meet
 actually do so. 
 The former axiom might seem to have an aspect of dimensionality, as it 
 fails if space is three-dimensional and circles are planar,  but 
 if ``circles are spheres'',  it is still valid, so it is really just about continuity, 
 not dimensionality.  We also added dimension-free versions of Pasch's axiom to address
 continuity when lines meet lines.  These are discussed in the next section.

\section{Euclid, Pasch, Peano: continuity and dimensionality}
In 1882,  Pasch introduced what became known as 
{\em Pasch's axiom}:  a line that crosses one side of a triangle
must meet another side, or the opposite vertex.  
See \cite{pasch1882} or \cite{pasch1926}.  The introduction
of this axiom marked the recognition that there was nothing
in the logical reasoning of Euclid to prove the existence of 
such intersection points.  
It seems likely that Pasch's motivation was {\em continuity}.  Following Dedekind, he was worried
about a line somehow sneaking through a ``gap'' that is not apparent to the human eye, and needed
an axiom to prevent that.%
\footnote{
It is probably not coincidental that Pasch's axiom was introduced
in the same century as the modern definition of real numbers
was developed, e.g., by Dedekind \cite{dedekind1872, dedekind1888} who called attention
to the need to fill gaps or ``cuts.''
}
  Such a concern probably never occurred to Euclid and his contemporaries.
Their lines were finite,  and their only worry about intersections of lines with other lines or circles
was that the lines needed to be long enough to reach.  Hence the phrase, ``let $AB$ be drawn through
to circle $PQR$.''  
In Euclid, points that appear to 
exist in the diagram are just taken for granted, or at best 
are said to be the result of ``drawing through'' a line.

\begin{figure}[ht]
\center{\includegraphics[width=0.45\textwidth]{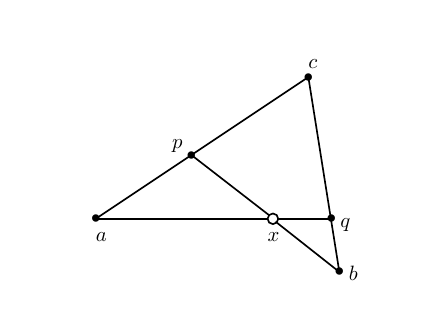}
\includegraphics[width=0.45\textwidth]{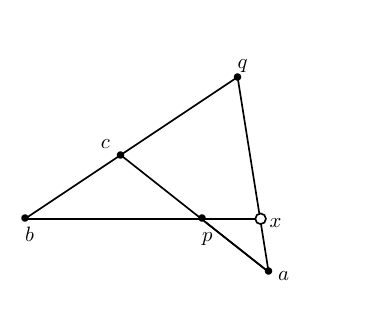}}
\caption{Inner Pasch (left) and outer Pasch (right).  Line $pb$ meets triangle $acq$ in one side $ac$, and meets an extension of side $cq$.  Then 
it also meets the third side $aq$.
 The open circles show the points asserted to exist. }
 \label{figure:pasch}
\end{figure}

Pasch's axiom  makes sense only in a two-dimensional context,
for if space is three-dimensional, then a line can certainly 
pass through just one side of a triangle.  Seven 
years after Pasch's publication,  Peano \cite{peano1889} 
introduced two versions
of Pasch's axiom that do make sense without a ``dimension axiom.''
These are known as ``inner Pasch'' and ``outer Pasch.''  They
are illustrated in Fig.~\ref{figure:pasch}.%
\footnote{Axiom XIII in \cite{peano1889} is outer Pasch, with $\B(a,b,c)$
written as $b \in ac$.  
Axiom XIV is inner Pasch.  Peano wrote everything in formal symbols 
only, and eventually bought his own printing press to print his books himself.
Peano did not explain his  motivation for introducing
the two-dimensional axioms of inner and outer Pasch.  Was it about dimensionality,
or did he just like the clean formulation? 
There is a slightly longer paragraph describing this history in~\cite{beeson2022}.
}
We use the convention that solid dots indicate points 
assumed to exist, while an open circle indicates a point that is asserted 
to exist.  

Pasch's axiom has two aspects:  continuity and dimensionality.  The line in the axiom cannot 
miss the rest of triangle completely, since space is two-dimensional.  But even if space is 
two-dimensional, Pasch's axiom still has a role to play in preventing a ghostly crossing
``between the points of a line.''  Peano's ``inner Pasch'' and ``outer Pasch''
isolate continuity from dimensionality.  We assumed those axioms in our formalization of 
Book~I. Euclid did not notice either of those problems, each of 
which only came to a head in the nineteenth century.

\section{Collinearity and non-collinearity}
A striking feature of our formalization of Book~I is that at least a third of the 
formal steps involve proving that certain points are not collinear---that is, that 
the diagram does not degenerate.  This issue already comes up in Prop.~I.1, in which
an equilateral triangle is constructed by intersecting two circles with centers at $A$
and $B$ and radius $AB$.  The definition of {\em triangle} involves the three vertices
being non-collinear.  But Euclid does not show that the three points in Prop.~I.1 are
not collinear.  Indeed, as we discussed in \cite{beeson2020}, he cannot do that without
adding another axiom.  In formalizing Book~I, we had to add non-collinearity hypotheses to
practically every proposition,  and then, those hypotheses have to propagate through to the
hypotheses of the propositions used in the proof.  There are a few tools to prove that
if certain points are non-collinear, then certain others are also,  and this accounts for
a substantial fraction of the formal steps.   We call this {\em infrastructure}.  
If we process the formal proofs back into English,  just dropping all the steps about 
non-collinearity, we obtain a decent approximation to the original.   Euclid used the
diagram for infrastructure.  We replace it by low-level reasoning.  In this paper, 
we will also omit those steps, but they are there in the formalization.

 \section{Euclid's intent}
 
% Before proceeding to the new axiom,
%we offer a somewhat fuller justification of this conclusion.
%A fuller justification is indicated, because there is an 
%alternative way of formalizing Euclid Book~II.  We {\em could}
%retain the possibility that space is three-dimensional, and 
%still have circles as planar figures,  if we were willing to 
%strengthen Euclid's Postulate~3.   Postulate~3 provides for the 
%construction of a circle with given center $P$ passing through
%the given point $P$.  It could be strengthened to provide for 
%the construction of a circle with given center $P$ passing 
%through the given point $B$ and containing a point in the plane 
%$PAB$, where $A$ is a third arbitrarily given point.  We would 
%simultaneously have to {\em weaken} the ``definition of incidence''
%for circles, as it would no longer be true that any point $X$
%with $PX = PB$ would lie on any circle with center $P$ passing through $B$.
%We believe that these changes would produce a formal theory 
%adequate to Euclid Books~I to IV, but not {\em faithful} to the 
%spirit of Euclid.  Therefore, we choose instead to simply add an 
%axiom formalizing Euclid's definition of circles as ``plane figures.''

Before proceeding, we discuss Euclid's language and intent more
closely.
In Book~III,  it seems certain that Euclid really intended circles
to be {\em plane figures}, as the definition in Book~I says.
Consider III.1,  in which Euclid constructs the center of circle $ABC$.
Although plenty of criticism has been leveled at Euclid's proof (see the 
commentaries in Heath \cite{euclid1956}), it is clear that the center
is to be found in the plane determined by the three points $ABC$.
Euclid is not proving that among the circles containing $A$, $B$, and $C$,
there is one with center in that plane.  But Euclid is not explicit
about that, and indeed his proof works without appealing to the
planar nature of circles.

Then what about the possibility that space is three-dimensional?
Since eventually Euclid discusses the regular polyhedra, it might
be possible that Euclid purposely structured his work on plane geometry
to apply to {\em any plane} in space.%
\footnote{
We proposed that possibility in \cite{beeson2019, beeson2020} 
  In Book~XI  Euclid introduces spheres,
but  not  as a primitive kind of figure,  like circles.   They are 
defined as the figure resulting when a ``semicircle with fixed diameter is
carried round and restored again to the same position from which it began to be moved.''  
}  
But there is evidence against that:
If Euclid had intended to allow that interpretation, 
Postulate~3 should have been stated in a stronger form,
permitting the construction of a circle with given center passing
through a given point {\em and lying in a given plane}.
But Euclid did not state Postulate~3 in that form, 
and he did sometimes refer to ``the'' circle with center $C$ passing through
point $B$.  We conclude that he meant what he said in the definition of 
circles as ``plane figures'',  and that the requirement that parallel 
lines be ``in the same plane'' was probably just meant to clarify, or to 
respond to the possible objection that lines not in the same plane would 
not meet.

Book~III, however, mentions
circles in every proposition.  It is therefore far from obvious 
(and indeed is not even true) that the axiomatic system of 
\cite{beeson2019} is adequate to formalize Book~III.  To do so, we will
 add one axiom, specifying that circles are ``plane figures''
as Euclid said in his definition of ``circle'', but never mentioned further.
One way of expressing this is 
\begin{postulate}[{\tt cyclicquad}] \label{postulate:cyclicquad}
Any cyclic quadrilateral has a pair of diagonals that cross.%
\footnote{We call it a postulate, instead of an axiom, because it is
used for constructing a point, as opposed to asserting a property of 
already-existing points. That principle is found in Proclus;
Euclid himself did not always follow it,
calling ``all right angles are equal'' a postulate, so we allowed the
phrase ``missing axiom'' in our title.}
\end{postulate}
That is, if $ABCD$ lie on a circle, then either $AB$ crosses $CD$, or 
$AC$ crosses $BD$, or $AD$ crosses $BC$.
That seems to be almost a literal translation of Euclid's 
``a circle is a plane figure.''%
\footnote{
Requiring crossing diagonals may appear to be stronger
than requiring meeting diagonals.
But for points on a circle the two are equivalent: if lines $AB$ and $CD$ meet 
at $X$ inside the circle, then by the converse of III.2, $AB$ crosses $CD$; and if $X$ is 
outside the circle, say with $\B(X,A,B)$ and $\B(X,C,D)$, then inner Pasch applied 
to triangle $XBD$ shows that $AD$ crosses $BC$.  
}

\section{Planarity in Euclid and Tarski}
This section discusses the following issues:
\begin{itemize}
\item What theorems about dimension are missing? 
\item Do they all follow from {\tt cyclicquad}?
\item Are they all equivalent in the Book~I system?
\item Why didn't Euclid notice the need for them? 
\end{itemize}

Euclid mentioned (and used implicitly) the notions of ``same side'' and ``opposite side'', e.g. 
in Prop.~I.7, but never defined those notions.  Hilbert defined them, but 
in a way that only works in two dimensions.  Tarski gave a definition that works
more generally. 
We remind the reader that $C$ and $D$ are on opposite
sides of $AB$ if there is a point between $C$ and $D$ that is collinear with $AB$.
Euclid mentions (and uses implicitly, e.g. in I.7), but never defines, 
``$C$ and $D$ lie on the same side of line $AB$.''  
Tarski defined $C$ and $D$ to be on the same side of $AB$ if 
there is a point $X$ such that both $C$ and $X$ are on opposite
sides of $AB$, and $D$ and $X$ are also on opposite sides of $AB$.
 Tarski's definition of ``same side'' came two millennia after Euclid, although ``opposite side'' is at least implicit in Euclid.
We intend to follow Euclid as closely as possible in our formalizations,
which means avoiding lengthy arguments using ``same side'', if possible.
When we formalized Book~I, several 
propositions were formulated using ``opposite side'', e.g.,
we can construct a perpendicular to a line at a point(I.12),
 or triangle (I.22) on a given line,  {\em on the 
opposite side of a given line from a given point}, where the italics
are what we added to Euclid's formulation. 

With our definition of ``coplanar'',  we can speak of ``the plane containing (or determined by) 
 three noncollinear 
points $ABC$'', which contains all points $X$ such that $ABCX$ are coplanar.

\section{Circles, Dimension, and Prop.~III.1}
\label{section:III.1}
It is illustrative to show how these considerations apply 
to Euclid's Prop.~III.1. 
That proposition is a construction ``to find the center of circle $ABC$''.
The phrasing of the proposition is slightly mysterious, since every circle
has a center, i.e., ``comes equipped with'' a center.  Are we to imagine that someone has drawn a circle 
in the sand,  smoothed out the center, and challenged us to 
find out where he had placed his compass point? 

 As many
commentators before us have noted, what is actually proved is 
that the center is the midpoint of a diameter 
that is a perpendicular bisector of the given chord $AB$.
As in Euclid, let  
$AB$ be the chord, $D$ the midpoint of $AB$, and $G$ the center.
Then Euclid says, ``draw $DC$ at right angles to $AB$.'' 
This could be viewed as selecting, from among the many perpendiculars
to $AB$ at $D$, the one that lies in the plane of the circle. 
That one would ``evidently'' meet the circle at some point $C$.
Euclid did not appreciate the possibility of ``gaps'' in a solid line,
that require a continuity axiom to rule out.  When he worried about 
lines not meeting, it was because they might be too short, or in the 
wrong direction.  The other intersection point $E$ of $CD$ with the 
circle is found by ``drawing $DC$ through to $E$''.

From the modern
point of view, Euclid's proof of III.1 
has gaps: 
\begin{itemize}
\item {\em Why is $D$ inside the circle?}
That  would require III.2. This defect of ordering was pointed
out long ago, as the commentaries in \cite{euclid1956} show.
\item{\em
Why do points $C$ and $E$ exist?}
That would follow from line-circle continuity, once we knew that 
$D$ is inside.
\end{itemize}
We therefore have to modify the statement or the proof, or both.  Euclid's 
proof shows that if we assume $C$ and $E$ are points on the circle,
with $D$ between them, and the center $G$ on the same side of $AB$ as 
$C$,  then the midpoint $F$ of $CE$ is the center $G$.   We chose to 
strengthen the hypotheses of III.1 in this way.  This weakens the 
proposition, but allows us to keep Euclid's proof and to keep his 
ordering, proving III.1 before III.2.  Then III.2 and III.3 can be proved 
just as Euclid stated them;  III.3 is stated in two parts, which we
label III.3A and III.3B.  

Then,  in the formalism of \cite{beeson2019}, we do not need
the axiom that circles are planar; we can construct the perpendicular
to $AB$ at $D$ to lie on the same side of $AB$ as the center $G$.
Then, as Euclid proves, angles
$FDB$ and $GDB$ are both right angles.  Euclid says this is 
impossible (unless $F=G$) since angle $FDB$ is greater than angle
$GDB$.  He leaves that statement unjustified, but that is where one 
needs to know that $G$ lies in the plane of the circle.  We get away
without appealing to any axiom that circles are planar, because
in the formalism of \cite{beeson2019}, if space is three-dimensional,
then ``circles are spheres'', so {\em any} perpendicular to $AB$ 
at $D$ will meet the circle by line-circle continuity. 
 
Then III.2 and III.3 can be proved following Euclid.
A corollary of III.2 is this:
\begin{corollary} \label{lemma:nothreeoncircle}
Three points on a circle cannot be 
collinear.
\end{corollary}
\smallskip

Euclid does not state the converse of III.2, namely, if point $E$
is collinear with chord $AB$, and $E$ lies inside the circle, then 
$E$ is on the chord $AB$, i.e., $E$ is between $A$ and $B$.  That
proposition was pointed out and proved by Camerer, and de Morgan's
proof is given in Heath's notes on the proposition.  However, it 
also has this simple proof: by line-circle continuity, line $AE$
meets the circle in  two points $P$ and $Q$ with $E$ between them.
By Corollary~\ref{lemma:nothreeoncircle}, those points must be $A$ and $B$, so 
$E$ is between $A$ and $B$.

\section{Proposition III.4: the missing axiom exposed}

\begin{figure}[ht]
\caption{Euclid's figure for III.4, showing the point $M$ that Euclid needs to exist to make $FEA < FEB$}.
\label{figure:III.4}
\includegraphics[width=0.5\textwidth]{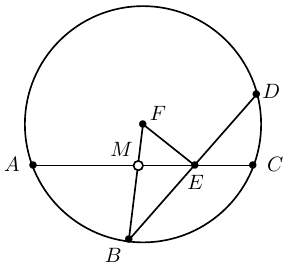}
\end{figure}

Euclid's III.4 is of special interest to us, because it cannot be
proved based on the axioms we used to formalize Book~I.  That 
proposition says that if two chords of a circle bisect each other,
their common point must be the center of the circle.  That of 
course is not the case if circles are really spheres (see Figure~\ref{figure:latitude}).
  Euclid's proof
goes like this:  if the common midpoint $E$ of chords $AC$ and $BD$
is not the center, then let $F$ be the center.  Then angles $FEA$ and 
$FEB$ are right angles.  See Fig.~\ref{figure:III.4}.
In the diagram it appears that $FEA$ is less
than $FEB$, which Euclid asserts without justification, and that 
would be a contradiction, completing the proof.  To prove that 
$FEA$ is less than $FEB$, Euclid would need to show $FEA$ is a part
of $FEB$;  and to do that, he would need to show that $FB$ crosses $EA$.
Since there is no commentary in Heath on III.4, it seems possible
that nobody pointed out the gap in this proof until now.  It is
an interesting gap, in that it requires us to somehow use the 
hitherto-unused part of the definition of circles as ``planar figures.''
Otherwise, there is nothing to prevent $F$ from lying out of the 
plane containing the rest of the diagram.
Taking ``planar figure'' literally,
 the center $F$ and the points $ABCD$ all lie
in the same plane.  Even then: it is still not obvious why $FB$ crosses $EA$.

To complete Euclid's proof, 
it would suffice if $FB$ crosses $AE$.  That missing point $M$ of intersection
is shown in Fig.~\ref{figure:III.4}, though not in Euclid's diagram. 
If it exists, then angle $FEA$ is less than angle $FEB$.  In formal terms,
by the definition of angle less than.  In Euclid's terms, because $M$
exists then $FEA$ is part of $FEB$, and the part is less than the whole.
The existence of $M$ requires that circles lie in planes, because otherwise,
the two bisecting chords might for example lie in the same horizontal plane
below the equator of a sphere, and the center $F$ would lie above that plane,
so the whole line (segment) $FB$ would lie above that plane, and $M$ would not exist.

Euclid's proof
suffers from another problem as well: he has treated only one case.
In general $AC$ does not have to meet $FB$, even if the figure is planar--
it might meet $FD$ instead.   That Heath
has no commentary on this proposition may indicate that 
Euclid's diagram was considered ``general enough''---Euclid
often treated only one case.  This problem does not involve
dimensionality and is readily dealt with by considering the other cases.

\section{Pasch's axiom and circles}
We separate out the case of Pasch's axiom for a triangle that is inscribed in a circle.
Of course, by IV.5 that will be every triangle, but it is still useful to give this 
special case a name.

\begin{figure}[ht]
\caption{{\tt circlePasch}: A chord crossing one side of an inscribed triangle and not containing the opposite vertex crosses another side.}
\label{figure:circlePasch}
\center{
\includegraphics[width=0.5\textwidth]{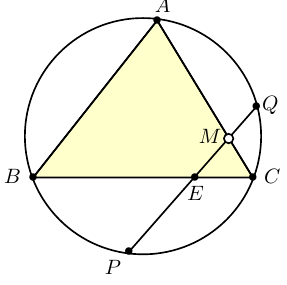}}
\end{figure}

\begin{lemma}\label{lemma:circlepaschimpliespasch}
{\tt circlePasch} is equivalent to Pasch's axiom.
\end{lemma}

\begin{proof} 
Suppose Pasch's axiom, and let points $A$, $B$, $C$, $P$, $Q$, and $E$ satisfy the
hypotheses of {\tt circlePasch}.  Pasch's axiom, applied to triangle $ABC$ and line $PQ$,
which crosses $BC$ at $E$, gives a point $X$ of line $PQ$ that is between $A$ and $B$ or 
between $A$ and $C$, or else line $PQ$ passes through $A$.  The last is impossible, since 
then $A$, $P$, $Q$ would be three collinear points on the circle.  In the other cases, $X$ is
inside the circle by III.2, and it is collinear with $PQ$, so $\B(P,X,Q)$ by the converse of
III.2.  Hence $PQ$ crosses $AB$ or $AC$.

Conversely, suppose {\tt circlePasch}, and let a line through points $E$ and $F$ cross side
$BC$ of triangle $ABC$ at $E$, with $F$ not on line $BC$.  By Prop.~IV.5, there is a circle
passing through $A$, $B$, and $C$.  By III.2, $E$ is inside it, so by line-circle continuity,
line $EF$ meets the circle in points $P$ and $Q$ with $\B(P,E,Q)$.  Neither $P$ nor $Q$ is 
$B$ or $C$, since otherwise line $EF$ would be line $BC$.  If $P$ or $Q$ is $A$, then line 
$EF$ passes through $A$.  Otherwise {\tt circlePasch} shows that $PQ$, and hence line $EF$,
crosses $AB$ or $AC$.
\end{proof}

\begin{lemma} 
\label{lemma:circlePasch}
 {\tt cyclicquad} implies circle Pasch.
\end{lemma}

\begin{proof}  Let $ABC$ be three distinct points 
on a circle.  Let $P$ and $Q$ be on the circle, 
and suppose $PQ$ crosses $BC$ at $E$,
and neither $P$ nor $Q$ is equal to $A$, $B$, or $C$. 
We must show $PQ$ crosses $AB$ or $PQ$ crosses $AC$. 
Applying {\tt cyclicquad} to $AQCP$, we have three cases:
\smallskip

{\em Case~1}, $AC$ crosses $QP$.  Then $PQ$ crosses $AC$.
That completes Case~1.
See Fig.~\ref{figure:cqimpcP1}.
\begin{figure} [ht]
\caption{Case 1, $M$ exists by {\tt cyclicquad}.}
\label{figure:cqimpcP1}
\center{\includegraphics[width=0.5\textwidth]{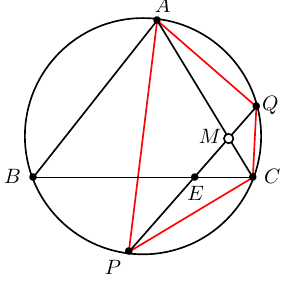}}
\end{figure}
\smallskip

{\em Case~2}, $AQ$ crosses $CP$ in a point $M$.   Applying
inner Pasch to $QEPMC$, we have point $D$ with 
$\B(C,D,E)$ and $\B(Q,D,M)$.  (See the left 
diagram in Fig.~\ref{figure:cqimpcP2}.)
\begin{figure}
\caption{Case 2, $M$ exists by {\tt cyclicquad}; $D$ exists by inner Pasch;  $G$ exists by outer Pasch.}
\label{figure:cqimpcP2}
\center{\includegraphics[width=0.45\textwidth]{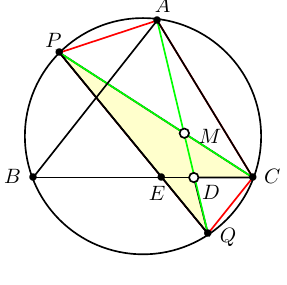} \qquad \includegraphics[width=0.45\textwidth]{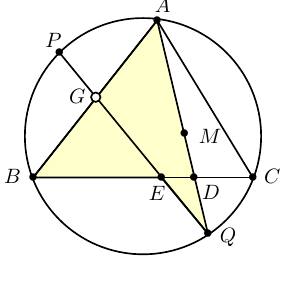}}
\end{figure}
Now, applying outer Pasch to $EQDAB$, we obtain a point $G$ 
such that $\B(B,G,A)$ and $\B(Q,E,G)$.  (See the right 
diagram in Fig.~\ref{figure:cqimpcP2}.)
Since $G$ lies on 
$AB$,  by III.2 $G$ is inside the circle.  By the converse
to III.2, since $G$ is collinear with $PQ$, we have $\B(P,G,Q)$.
Therefore $PQ$ crosses $AB$.  That completes Case~2.
\smallskip

{\em Case~3}.  $AP$ crosses $QC$.  This is proved like Case~2, switching
(the labels) $P$ and $Q$.  We also need the hypothesis $P \neq A$, where
before we used $Q \neq A$.
\end{proof}

\section{Sides of a line}
Euclid did refer to points being on the same side or on opposite sides of a line, 
e.g. in Prop.~I.12.  But he never defined either concept,  apparently relying
on the diagram.  In formalizing Book~I,  we supplied Tarski's definitions.
Hilbert worked only in two dimensions, so his definition of ``$P$ and $Q$ are on same side of line $L$''
could just be that $PQ$ did not meet $L$;  but Tarski's definition works even if space has more than 
two dimensions, and means that $P$, $Q$, and $L$ all lie in one plane, and $P$ and $Q$ are in the 
same half-plane of that plane.  Consequently, dimensionality is not an issue in Book~I; there are only
a couple of uses of the concept of ``sides of a line'' and they work with Tarski's definition.

But in Book~III, in order to supply the infrastructure for Prop.~III.9,  we need the principle that 
given a line $AB$, and two points $P$ and $Q$ not collinear with $AB$,  then either $P$ and $Q$ are 
on the same side or on opposite sides of line $AB$ (extended if necessary).  That is not provable, of 
course, without a dimension axiom.  But by the time we arrive at Prop.~9, we have Pasch available.
Hence we can prove the following theorem:

\begin{theorem}[{\tt twosides}] \label{theorem:twosides} 
Let $A$ and $B$ be distinct points and $P$ and $Q$ distinct points, each not collinear with $AB$. Then
either $P$ and $Q$ are on the same side of $AB$ or they are on opposite sides of $AB$.
\end{theorem}

\begin{remark}  We use Pasch's axiom in the proof; this theorem is not provable in the Book~I system. 
\end{remark}

\begin{proof}[Proof of Theorem~\ref{theorem:twosides}]  Let $A$, $B$, $P$, $Q$ be given.
First, $A$ and $B$ cannot both be collinear with $PQ$, since then $P$ would be collinear
with $AB$.  Interchanging $A$ and $B$ if necessary, we may assume that $P$, $A$, $Q$ are
not collinear.  Extend $PA$ beyond $A$ to a point $X$, so $\B(P,A,X)$.
Then $QPX$ is a triangle, and line $AB$ crosses its side $PX$ at $A$.
See Figure~\ref{figure:twosides}.

\begin{figure}[ht]
\begin{centering}
\includegraphics[width=0.4\textwidth]{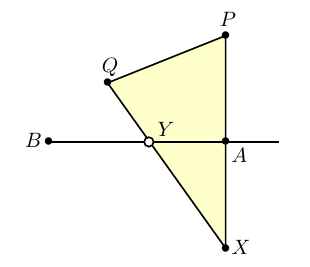}
\hskip0.5cm
\includegraphics[width=0.4\textwidth]{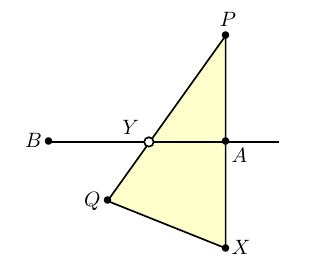}
\caption{Pasch implies {\tt twosides}.  Left, $P$ and $Q$ on the same side of $AB$;
right, on opposite sides.}
\label{figure:twosides}
\end{centering}
\end{figure}

By Pasch's axiom, line $AB$ meets side $QP$ or side $QX$ at some point $Y$, or 
passes through $Q$.  It does not pass through $Q$, since $Q$ is not collinear with $AB$.
If $\B(Q,Y,P)$, then $P$ and $Q$ are on opposite sides of $AB$.  If $\B(Q,Y,X)$,
then $P$ and $Q$ are on the same side of $AB$, as witnessed by $X$: we have
$\B(P,A,X)$ and $\B(Q,Y,X)$, with $A$ and $Y$ collinear with $AB$.
\end{proof}

\noindent Theorem~\ref{theorem:twosides} has a converse, which closes the cycle of
implications in Section~\ref{section:planarity}.  It is not needed for Book~III.

\begin{lemma}\label{lemma:twosidescq}
{\tt twosides} implies {\tt cyclicquad}.
\end{lemma}

\begin{figure}[ht]
\caption{Lemma~\ref{lemma:twosidescq}, Case~1: $A$ and $C$ are on opposite sides of $BD$.}
\label{figure:twosidescq1}
\begin{center}
\includegraphics[width=0.3\textwidth]{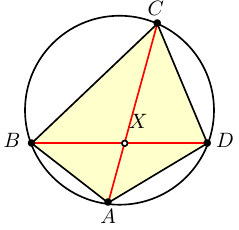}
\end{center}
\end{figure}

\begin{figure}[ht]
\caption{Lemma~\ref{lemma:twosidescq}, Case~2: $A$ and $C$ on the same side of $BD$.
$W$ exists by outer Pasch (left); then $Z$ exists by outer Pasch (right).}
\label{figure:twosidescq2}
\begin{center}
\includegraphics[width=0.3\textwidth]{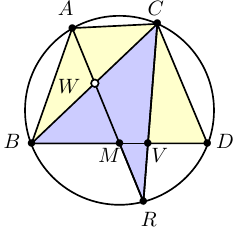}
\qquad
\includegraphics[width=0.3\textwidth]{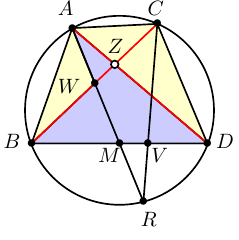}
\end{center}
\end{figure}

\begin{proof}
Let $ABCD$ lie on a circle.  By {\tt twosides}, $A$ and $C$ are on opposite sides 
of $BD$ or on the same side.  If opposite, the crossing point is inside the circle 
by III.2, so $AC$ crosses $BD$ by the converse of III.2 (Fig.~\ref{figure:twosidescq1}).
If on the same side, let $M$ be the midpoint of $BD$, and let $AM$ meet the circle 
again at $R$.  By plane separation, $CR$ crosses $BD$ at some $V$; by symmetry we may
assume $\B(B,M,V)$.  Then two applications of outer Pasch, each followed by the converse 
of III.2, give first $W$ and then $Z$, so $AD$ crosses $BC$ (Fig.~\ref{figure:twosidescq2}).
\end{proof}

\section{Planarity}

\begin{theorem}[{\tt fourcoplanar}] \label{theorem:fourcoplanar}
{\tt cyclicquad} implies that any four distinct points are coplanar.
\end{theorem}

\begin{proof}
Let $A$, $B$, $C$, $D$ be distinct.  If $C$ is collinear with $AB$, then $AB$ meets $CD$
(at $C$), and similarly if $D$ is collinear with $AB$, or with $AC$.  So we may assume
that neither $C$ nor $D$ is collinear with $AB$, and $D$ is not collinear with $AC$.
By {\tt twosides} (Theorem~\ref{theorem:twosides}), $C$ and $D$ are on opposite sides of $AB$ or on the same side.
If opposite, then $AB$ meets $CD$.  If the same side, then by {\tt twosides} again,
$B$ and $D$ are on opposite sides of $AC$ or on the same side.  If opposite, then
$AC$ meets $BD$.  If the same side, then $D$ is inside angle $BAC$, in the sense that
it is on the same side of $AB$ as $C$ and on the same side of $AC$ as $B$.  Then by the
crossbar theorem, line $AD$ crosses segment $BC$, so $AD$ meets $BC$.
\end{proof}

\noindent{\em Remark}.  The crossbar theorem in the form used here (formally,
{\tt insidecrossbar}) is not among the Book~I theorems; we prove it from Pasch's axiom.
Extend $CA$ beyond $A$ to $K$, and apply Pasch to triangle $BCK$ and line $AD$, which
crosses side $CK$ at $A$.  Line $AD$ does not pass through $B$, and if it met side
$BK$ at a point $X$, then $X$ would lie both on the same side of $AB$ as $C$
(because $X$ is on ray $AD$, or else $D$ and $B$ would be on opposite sides of $AC$),
and on the opposite side (because $X$ is on ray $BK$).  So line $AD$ crosses $BC$.
\medskip

To summarize the situation:  Euclid never  stated a 
dimension axiom (such as ``any four points are coplanar'').
But he did implicitly assume the ``definition of incidence'' and
he did explicitly state that circles lie in planes.
So the ``seeds'' of a dimension axiom are clearly present in Euclid.

There is no evidence that Euclid realized that the
definition of circles as ``plane figures'' implied that all points
lie in the same plane.  He never referenced that definition
explicitly or explained what ``plane figure'' meant, and never explicitly
stated the definition of incidence for circles, but only implied it 
by often speaking of ``the circle with center $P$ passing through $B$''.

\section{Proposition~III.4}
 
\begin{proposition}[Euclid's Prop.~III.4] \label{theorem:III.04}
If two chords of a circle bisect each other, their intersection point is the center of the circle.
See Figure~\ref{figure:III.4}.
\end{proposition}

\begin{remark}  We use {\tt twosides} in the proof; this theorem is not provable in the Book~I system. 
\end{remark}

\begin{proof}[Proof of Proposition~\ref{theorem:III.04}]
 Let the chords be $AC$ and $BD$, bisecting each other at $E$, and let $F$ be the
center of the circle, as in Fig.~\ref{figure:III.4}.  Suppose, for proof by contradiction,
that $F \neq E$.

First, $F$ is not collinear with $AC$.  For if it were, then since $FA = FC$,
$F$ could not lie outside the segment $AC$, so $F$ would be the midpoint of $AC$;
then $F = E$, since the midpoint is unique.  Similarly, $F$ is not collinear with $BD$.

Since $FA = FC$ and $EA = EC$, triangles $FEA$ and $FEC$ have their three sides equal,
so by Prop.~I.8, angle $FEA$ equals angle $FEC$.  These are adjacent angles on line $AC$,
so both are right angles.  In the same way, angles $FEB$ and $FED$ are right angles.

By Theorem~\ref{theorem:twosides}, since neither $F$ nor $B$ is collinear with $AC$,
$F$ is either on the same side of $AC$ as $B$, or on the opposite side.
\smallskip

{\em Case~1},  $F$ is on the opposite side of $AC$ from $B$. Then by the definition of ``opposite side'',
there is a point $M$ between $F$ and $B$ such that $M$ is collinear with $AC$.
Since $\B(F,M,B)$ and $B$ is on the circle, $M$ is inside the circle; then by the
converse of Prop.~III.2, $\B(A,M,C)$.  Also $M \neq E$, since otherwise $F$ would
be collinear with $E$ and $B$, and hence with $BD$.  Since $M$ and $E$ both lie between $A$ and $C$,
$M$ lies on ray $EA$ or on ray $EC$; hence angle $FEM$ is equal to angle $FEA$ or to
angle $FEC$, and in either case it is a right angle.  Since $\B(F,M,B)$, angle $FEM$ is
less than angle $FEB$, by the definition of ``less than'' for angles.
(This is the point $M$ that Euclid needs, shown in Fig.~\ref{figure:III.4}.)
But angle $FEB$ is also a right angle, and all right angles are equal, so
angle $FEM$ is less than an angle equal to itself.  That is impossible.
\smallskip

{\em Case~2}, $F$ is on the same side of $AC$ as $B$.  Now $B$ and $D$ are on opposite
sides of $AC$, since point $E$ is between $B$ and $D$ and lies on $AC$.  Then by
the plane separation principle, $F$ is on the opposite side of $AC$ from $D$.
Since angle $FED$ is also a right angle, the argument of Case~1, with $D$ in place of $B$,
again yields a contradiction.
\smallskip

Hence $F = E$; that is, the intersection point of the chords is the center.
\end{proof}

\section{Proposition III.5}
In Prop.~III.5, Euclid says that ``two circles that cut each other
have the same center.''  He nowhere defines the concept ``cut''
that is mentioned here.  Heath's commentaries on III.5 show that the 
concept has been thoroughly discussed; we do not repeat the discussion.
Heath says that it suffices to prove that if the circumferences of 
two circles have a point in common, they cannot have the same center;
 moreover, this change
combines III.5 and III.6,  which differ only in the diagram, but not 
in the proof.  This is not quite true, because two circles not in the
same plane certainly may meet.

Euclid's proof needs two points $F$ and $G$,
one on each circle, with $\B(E,F,G)$.  He merely says ``let $EFG$
be drawn through at random.''  
We follow the general plan of 
modifying the statement to correspond to Euclid's proof, rather than
adding modern steps to Euclid's proof.   In this case that means
that $\B(E,F,G)$ is just added to the hypotheses.  Alternately we
could define ``cut'' in such a way to provide $E$ and $F$; but we 
did not do that, as it would have dragged steps into the proof that 
Euclid did not take.  

Why did Euclid include both III.5 and III.6, whose proofs are 
identical and whose statements become identical if we remove the 
unused mentions of ``cut'' and ``touch''?  Perhaps because 
it was felt that something different was involved in the existence
of $F$ and $G$.  See the commentaries in Heath for more discussion.

\section{Proposition III.7A} 
Here is Euclid's statement of Proposition ~III.7:
\begin{quote}
{\em 
If on the diameter of a circle a point is taken which is not the center of the circle, and from the point straight lines fall upon the circle, then that is greatest which passes through the center, the remainder of the same diameter is least, and of the rest the nearer to the straight line through the center is always greater than the more remote; and only two equal straight lines fall from the point on the circle, one on each side of the least straight line.
}
\end{quote}
Let the center be $E$ and the ``point not the center'' be $F$,
and the three points be $G$, $H$, and $K$.
Proposition~III.7 is really two separate propositions,
 the first about the 
lengths of lines $GF$, $HF$, $KF$, and the second 
(after the semicolon) that there 
are exactly two lines equal to a given line from $F$. (Perhaps Euclid
combined them for convenience in drawing one diagram.)  In 
III.5 and III.6, he had one proposition proved twice, and 
then in III.7, he has two propositions rolled into one.
We call these propositions III.7A and III.7B.

We first take up III.7A.  The imprecision in Euclid's phrase
``nearer to the straight line through the center'' 
was noted long ago, as the commentary in Heath makes clear:
Two interpretations
of the proposition are possible, whether the angles with vertex $E$
or vertex $F$ are considered.  Taking the vertex at $E$ corresponds to 
Euclid's proof, so we formalize that version.   
At the first deduction in Euclid's proof, he wants to apply I.20
to triangle $EGF$.  He neglects to prove that $EGF$ {\em is} a 
triangle, i.e., the three vertices are not collinear.  It may 
appear that we have to add that hypothesis.  But from the 
hypothesis $\angle HEF < \angle GEF$, we can prove the existence
of point $M$ where $HE$ crosses $GF$. Here we give $M$ the name 
chosen by de Morgan, according to the notes in Heath.  Then it 
can be proved that $GEF$ is a triangle, so we do not need to assume that.
After that, Euclid's proof can be straightforwardly formalized.

\section{Proposition III.7B}

\begin{figure}[ht]
\caption{Proposition III.7b.  We cannot have $FG=FH=FK$.}
%Why is $\angle FEH < \angle FEK$?}
\label{figure:III.7b}
\begin{center}
\includegraphics[width=0.5\textwidth]{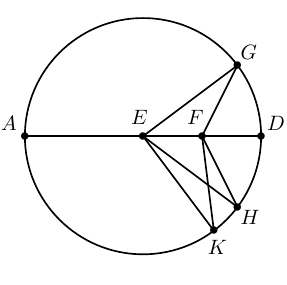}
\end{center}
\end{figure}

Proposition III.7B is much more interesting, because it
contains Tarski's 
 dimension axiom asserting formally that space is two-dimensional
 \cite{tarski-givant}.
Namely,  given two distinct points $E$ and $F$,
 it is impossible that three different points could be equidistant
 from $E$ and equidistant from $F$.  See  Fig.~\ref{figure:III.7b}
 (but note that $F$ need not be inside the circle, as shown in the figure).
 
 Of course, that fails in the
 ``circles are spheres'' interpretation: observe that as soon as 
you allow yourself to imagine that the figure is three-dimensional,
$FG=FH=FK$ looks quite possible.  Therefore, to prove III.7B,
 we will have to use {\tt cyclicquad} or one of 
its consequences.  Judging by the (lack of) commentary in Heath,
the fact that this proposition asserts space is two-dimensional
seems  not to have been noted before now.   The only thing in 
Euclid that requires space to be two-dimensional is the single 
word ``planar'' in the definition of ``circle.''  Euclid never
mentioned that word again, so his proof of III.7B is seriously
flawed.  It turns out to be a difficult fix, but in this section
we show that it follows from Pasch.   The fact that {\tt cyclicquad}
proves Tarski's dimension axiom shows that {\tt cyclicquad} 
does not need supplementation: it does suffice to prove space
is two-dimensional.

\begin{figure}[ht]
 \caption{Proposition III.7B.  To show $\angle KED > \angle HED$ we
 would require a witness shown by the open circle.}
\label{figure:witness}
\begin{center}
\includegraphics[width=0.5\textwidth]{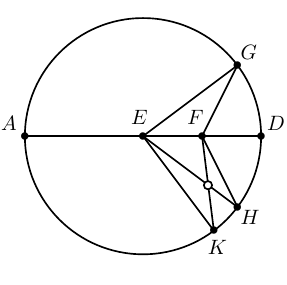}
\end{center}
  \end{figure}

Euclid's proof applies the first part of 
the proposition (here called III.7A) to conclude that $FK$ cannot 
be equal to $FG$ and $FH$, because $FH$ is ``nearer to the straight
line through the center.''  As we (and Heath) interpret III.7,
that requires showing that angle $KED$ is greater than angle $HED$
(or less than it).   See  Fig.~\ref{figure:III.7b}. That would 
require, in Euclid's terms,
 showing that angle $HED$ is ``part of'' angle $KED$; using
 the modern definition of angle ordering (see \cite{beeson2020}),
 we need a ``witness''.  That would be a point
 lying on both $EF$ and $HK$,  shown 
 by the open circle in Fig.~\ref{figure:witness}.
 That point would also witness that the two angles being compared
 lie in the same plane.  Our point is that there is nothing in 
 Euclid to guarantee that they do. 
 
We break III.7B into two propositions.  The first one corresponds
to the proposition Euclid apparently intended;
but to make his proof work, we need an extra hypothesis,
which forces the figure into a plane. Then, intuitively, two of the 
radii to the three points must meet.  
  After that we move on to the dimensional
issue,  of using a new postulate expressing that circles are planar 
to show that indeed $AG$ does cross $HD$ (for some two $G$ and $H$
of three points on the circle).

\begin{lemma}\label{lemma:III.07Bhelper}
Suppose $G$ and $H$ both lie on a circle with center $E$, and 
are equidistant from a point $F \neq E$.  Suppose $AED$ is 
a diameter and $\B(A,E,F)$, and $H$ is not collinear
with $AD$.   Then $AG$ does not 
cross $HD$.
 \end{lemma}
 
\noindent{\em Remark}.  This lemma corresponds closely to 
Prop.~III.7 in Euclid, ignoring the three-dimensional issue that 
is central in this paper.  Assuming $AG$ crosses $HD$ forces the 
diagram into a plane.  There remain point-existence issues to be 
solved with inner and outer Pasch.  But the new postulate is not needed.
\smallskip

\noindent{\em Remark}. Euclid's diagram shows $F$ inside the circle,
but the statement does not require it.  $F$ might be on or outside
the circle as well as inside.
\smallskip
 
\begin{proof}  Assume that $G$ and $H$  lie on a 
circle with center $E$, and are all equidistant from $F \neq E$. 
Let $AD$ be a diameter such that $\B(A,E,F)$.   
 Suppose that $AG$ crosses $HD$.  We must 
derive a contradiction.

Let $P$ be the point of intersection of $AG$ and $HD$,
so we have $\B(H,P,D)$ and $\B(A,P,G)$.  See Fig.~\ref{figure:III.7B1}.

\begin{figure}[ht]
\caption{Prop. III.7B, case 1: $AG$ crosses $HD$ in $P$}
\label{figure:III.7B1}
\begin{center}
\includegraphics[width=0.45\textwidth]{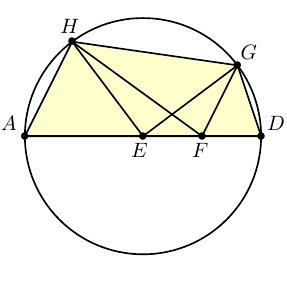}
\quad
\includegraphics[width=0.45\textwidth]{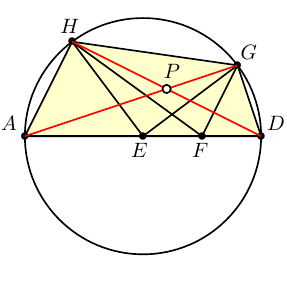}
\end{center}
\end{figure}

Since $H$ is not collinear with $AD$,  $AHD$
is a triangle.  Then we can 
apply inner Pasch to the configuration $HPDEA$.
The result is a point $Q$ with $\B(A,Q,P)$ and $\B(H,Q,E)$.  
See Fig.~\ref{figure:III.7B2}.

\begin{figure}[ht]
\caption{Prop. III.7B, case 1: First
find $Q$ by inner Pasch, then $M$ by outer Pasch.
$M$ witnesses that $\angle GED < \angle HED$.}
\label{figure:III.7B2}
\begin{center}
\includegraphics[width=0.45\textwidth]{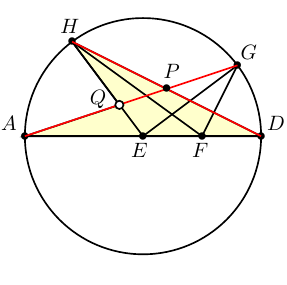}
\quad
\includegraphics[width=0.45\textwidth]{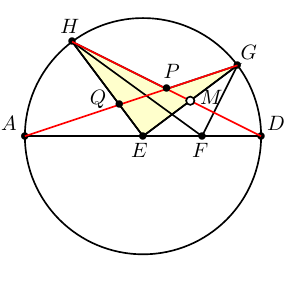}
\end{center}
\end{figure}

Then $\B(A,Q,G)$ and $\B(A,P,G)$. It follows that we
also have $\B(Q,P,G)$, and by the symmetry of betweenness,
also $\B(G,P,Q)$.

We wish to apply outer Pasch to the figure $GPHQE$.  In 
order to do that we must check the hypothesis that $HEG$
are not collinear.  This is a typical piece of ``infrastructure''
reasoning, which uses the fundamental lemma that if $abc$ are collinear,
and $abd$ are
collinear, and $a \neq b$, then $bcd$ are collinear.
 We sketch the proof, as an illustrative example of this
type of mundane reasoning. Formally it takes almost fifty steps,
as various points have to be proved distinct to apply the 
lemma.

Suppose $HEG$ are collinear.  Then the following triples of points
are each collinear: $HEQ$, $EQG$, $QEG$; $PQA$, $PQG$, $QGA$, $QGE$, $GAE$.  Then 
$AEG$, $AED$, and then by Lemma~\ref{lemma:nothreeoncircle},
we have $G=D$.  Since $AQG$ are collinear and $G=D$, we have
$AQD$ collinear.   Since $AED$ are collinear we have both
$ADE$ and $ADQ$ collinear; hence $DEQ$ are collinear.
Then $QED$ and $QEH$ are both collinear; hence $EDH$ is 
collinear.  Since $EDA$ are collinear we have $DHA$ 
collinear.  Hence $ADH$ are collinear; but that contradicts
the hypothesis.  So at last we have verified that $HEG$ are
not collinear.  
\smallskip

Then we can apply outer Pasch to $GPHQE$.  The result 
is a point $M$ on $EG$ such that $\B(H,P,M)$.  Since $M$ is 
on $EG$, it lies inside the circle, so by the converse of 
III.2,  $\B(H,M,D)$.   We wish to use  line $HMD$ as a witness that angle 
$DEG$ is less than angle $DEH$.  

That requires us to first show that
angle $DEG$ is not zero, i.e., $DEG$ are not collinear. By hypothesis,
$ADH$ are not collinear.    We have
 $G \neq A$ since $\B(A,P,G)$.   We have $PDH$ collinear
 and $PGA$ collinear.  If
$G=D$, we would have $PDA$ collinear, so
$DHA$ would be collinear, contrary to hypothesis.  Therefore $G \neq D$.
Then $G$, $A$, and $D$ are three distinct points on the circle.
By Lemma~\ref{lemma:nothreeoncircle}, they are not collinear.
 Now suppose $DEG$ are 
collinear. Then $EDG$ are collinear.  Since $EDA$ are collinear
and $E \neq D$, we have $DGA$ collinear. Hence $ADG$ are collinear,
contradiction.  Therefore $DEG$ are not collinear.
\smallskip

Since $DEG$ are not collinear, we can use line $HMD$ in the 
definition of angle less than to show that $DEG$ is less than 
angle $DEH$.  By the definition of equal angles, angle $DEH$
is equal to angle $FEH$, and angle $DEG$ is equal to angle $FEG$.
Since angle ordering respects equality of angles, we have
angle $FEG$ less than angle $FEH$.

 On the other hand, since $GF = HF$ and $GE=HE$,
and $EF=EF$, 
the triangles $GEF$ and $HEF$ are congruent.  Therefore
(formally, by the definition of equal angles),
angle $FEG$ is equal to angle $FEH$.  Then
angle $FEH$ is less than itself, which is impossible.%
\footnote{Although Euclid never proved the surprisingly 
difficult theorem that an angle cannot be less than itself, 
we did so, and computer-checked a proof, in 
the course of checking Book~I.}
\end{proof}

Before moving on to the dimensionality issue in III.7,
there is the ``degenerate'' case to dispose of:

\begin{lemma}[noncollinearity] \label{lemma:degenerate}
Suppose $G$ and $H$ are 
distinct points lying on a circle, and equidistant from a 
point $F$ that is not the center. Let $AD$ be a diameter 
through $F$. Then neither $G$ nor $H$ is collinear with $AD$.
\end{lemma}

\begin{proof}  Let $E$ be the center of the circle.
Renaming the endpoints of the diameter if necessary, we 
can assume $\B(A,E,F)$.

First I say that at least one of $G$ and $H$ is not collinear with $AD$.
Suppose, for proof by contradiction, 
that $G$ and $H$ are both collinear with $AD$.  By Lemma~\ref{lemma:nothreeoncircle}
the only points on a circle that are collinear with
a diameter are the endpoints of that diameter. Since $G$
and $H$ are on the circle and distinct,
one of them must be equal to $A$ and 
the other to $D$, say $G=A$ and $H=D$.   
Then $AF=DF$.  Since $\B(A,E,F)$ and $\B(A,E,D)$,
we have by outer connectivity that $\B(E,F,D)$ or $\B(E,D,F)$
or $D=F$.  
\smallskip

Case~1:  $\B(E,F,D)$. Then $\B(A,F,D$).  Since $AF=DF$,
$F$ is the midpoint of $AD$.  Since the midpoint is unique, 
$F=E$, which contradicts the hypothesis.  Alternately, we can argue
directly (essentially reproving the uniqueness of the midpoint):
$HF=DF < DE = AE < AF = GF$,  so $HF < GF$, contradicting $HF=GF$.  
\smallskip

Case~2:  $\B(E,D,F)$.  Then $AD < AF$, by definition of $<$. 
From $\B(A,E,D)$ and $\B(E,D,F)$ we get $\B(A,D,F)$, so $DF<AF=DF$, a contradiction.
\smallskip

Case~3: $D=F$.  Then $GF = AD$ while $HF=DD$.  Since $GF=HF$,
we have $AD=DD$.  But there is, in our formalism, an axiom 
{\tt nocollapse}, which
 says if a line with distinct endpoints is congruent to 
another line, then that line also has distinct endpoints.
Since $AD$ has distinct endpoints, and $DD$ does not,
this case is impossible.
Therefore $AD$ cannot be equal to $DD$, so $D=F$ is also impossible.
That contradiction depends on the assumption that both $G$ and 
$H$ are collinear with $AD$.  Therefore, as claimed,
at least one of them is not collinear with $AD$.
\smallskip

Without loss of generality, we may assume $G$ is not collinear with
$AD$.  Assume, for proof by contradiction, that $H$ is collinear with
$AD$.  As above, $H=A$ or $H=D$.   If $H=A$, then 
$FH=FA > FG$ by III.7A.  But that contradicts the hypothesis $FH = FG$.
If $H=D$, then $FH = FD < FG$ by III.7A, again contradicting the 
hypothesis $FH=FG$.  That contradiction shows that 
$H$ is not collinear with $AD$.  
\end{proof}

\begin{proposition}[Euclid III.7B] \label{proposition:III.07B}  Let $F$ be a point
on a diameter of a circle, that is not the center.
If $G$, $H$, and $K$ are distinct points all lying on the circle, 
 then they cannot all three be equidistant from $F$.
  \end{proposition}
  
\noindent{\em Remarks.} (1) The proof uses {\tt cyclicquad}.
(2) Euclid's wording does not allow the point $F$
to be outside the circle.  Though the proposition is still valid 
in that case,  there are more cases to consider.  Also, if the
hypothesis only said ``$F$ is not the center'', then we would need
line-circle continuity to construct a diameter through $F$.  Euclid
avoided needing to ``draw $EF$ through to the circle'' by postulating
that $F$ is on a diameter.
\smallskip

\begin{proof}[Proof of Prop.~\ref{proposition:III.07B}] Assume that $G$, $H$, and $K$  lie on a 
circle with center $E$, and are all equidistant from $F \neq E$. 
By hypothesis, $F$ lies on a diameter of the circle; let $A$ and $D$
be the endpoints of this diameter, named so that $\B(E,F,D)$.

By Euclid's
Postulate~3, there is a circle $C$ of center $E$ and 
radius $ED$.  Since $G$, $H$, and $K$ are equidistant from 
$E$, they all lie on $C$.%
\footnote{Technically, we do not have equality of circles 
in our formalism; but $C$ and the original circle of the 
hypothesis are ``the same'' in the sense that they have the 
same center and equal radii, so the same points lie on them.}

By Lemma~\ref{lemma:degenerate},  none of the three points $G$, $H$, $K$ are
collinear with $AD$.  

By Lemma~\ref{lemma:III.07Bhelper}, $AG$ does not 
cross $HD$, and similarly $AK$ does not cross $HD$.
Since $H$ is not collinear with $AD$,  $H$ is distinct
from $A$ and $D$, and by hypothesis $H\neq G$.
Since $G$ is not collinear with $AD$, $G$ is distinct 
from $A$ and $D$.  Hence all four points $AGDH$ are
distinct and lie on circle $C$.
Then $AGDH$ is a cyclic quadrilateral.  By {\tt cyclicquad},
its diagonals cross.  That is, $AG$ crosses $DH$, or $AH$ crosses $DG$,
or $GH$ crosses $AD$.
By Lemma~\ref{lemma:III.07Bhelper}, 
 $AG$ does not cross $DH$.   Similarly, $AHGD$ is a cyclic 
 quadrilateral, so by Lemma~\ref{lemma:III.07Bhelper}, 
 $AH$ does not cross $DG$.  Therefore the third alternative holds:
 $GH$ crosses $AD$. Let $Q$ be the point of intersection. 
 See Fig.~\ref{figure:Q}.
 
\begin{figure}[ht]
\caption{$GH$ crosses $AD$ at $Q$.  Then $AG=AH$, $DG=DH$, $GQ=HQ$,
and angles $AQG$ and $AQH$ are right angles.}
\label{figure:Q}
\begin{center}
\includegraphics[width=0.5\textwidth]{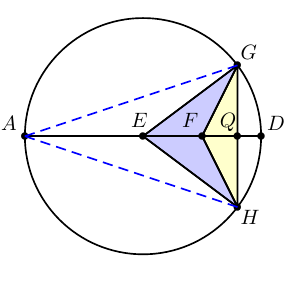}
\end{center}
\end{figure}
 
 Since $EG = EH$ and $FG = FH$, and of course $AE=AE$ and $EF=EF$
 and $\B(A,E,F)$, by the five-line axiom we have $AG=AH$.
Readers unfamiliar with the five-line axiom can find it 
 in \cite{beeson2020}, or can show directly that triangles $AEG$ and 
 $AEH$ are congruent by SAS, since angles $AEG$ and $AEH$ are exterior
 angles of congruent triangles $GEF$ and $HEF$.   
 
We also do not know the position of $Q$ with respect to $E$;  
we only know $\B(A,Q,D)$.  We might even have $Q=E$.  But 
at least, we can apply the five-line theorem (a corollary of the 
five-line axiom) to $AQEG$ and $AQEH$
to conclude $GQ=HQ$.  That conclusion does not depend on 
the planarity of the circle, and would still be valid if the figure
did not lie in a plane.  But $\B(G,Q,H)$ does depend on planarity:
it came from our new axiom, which gave us $Q$.   Together with the facts that $AG=AH$ and $GQ=QH$,
that implies that angles $GQA$ and $HQA$ are right angles.  In other 
words,  $H$ is the reflection of $G$ in line $AD$.
 
 Now we may repeat the above arguments,
with $K$ in place of $H$.  In that way, 
 we prove that $K$ is the reflection
of $G$ in line $AD$. That is, $GK$ meets $AD$ at a point $R$ on $AD$,
with $R$ between $G$ and $K$,
and makes a right angle there, and $GR=KR$.   Then  $R=Q$ by the uniqueness of 
dropped perpendiculars from $G$ to $AD$.  

Since $R=Q$ and $GR=KR$, we have $GQ=KQ$.  But also $GQ=HQ$. 
Then both $K$ and $H$
lie on line $GQ$ with $\B(G,Q,K)$ and $\B(G,Q,H)$ and $QK=QH$.
Then $K=H$,
by the uniqueness of line extension. But that contradicts the 
hypothesis $K \neq H$.  
\end{proof} 

\section{The 19th century planarity principles}
\label{section:planarity}
In the course of formalizing Book~III,  there are places where Euclid's proofs
are incomplete,  but can be fixed by appealing to one of these ``planarity principles'', which
were introduced in the nineteenth century or later:

\begin{itemize}
\item {\tt cyclicquad}: the diagonals of a quadrilateral inscribed in a circle must cross.   
\item {\tt circlePasch}: if a chord of a circle crosses one side
of an inscribed triangle, then it crosses another side (or contains the
opposite vertex).  
\item {\tt Pasch}:  Pasch's axiom (1882), if a line crosses one side of a triangle
then it crosses another side (or contains the opposite vertex).
\item {\tt Prop.III.07B} Tarski's dimensionality axiom (for $n=2$), which is Euclid's III.7B: you cannot
have three points, each equidistant from the same two points.
\item {\tt twosides}: two points not collinear with $AB$ are either on the 
same side of $AB$, or on opposite sides.
\end{itemize}

We picked {\tt cyclicquad} as the ``missing axiom'', and proved the rest, so 
in formalizing Book~III, they are all available when planarity is an issue.
Since they are all equivalent, the choice of {\tt cyclicquad} as an axiom 
was an esthetic issue, not a logical or geometrical issue.
 The implications we
prove (in the Book~I system) are
\begin{itemize}
\item {\tt cyclicquad}  $\imp$ {\tt circlePasch}
\item {\tt circlePasch} and {\tt PropIV.5} $\imp$ {\tt Pasch}
\item {\tt Pasch} $\imp$  {\tt twosides} 
\item {\tt twosides} $\imp$ {\tt cyclicquad}
\end{itemize}
Since each implies the next, and the last implies the first, they are all equivalent.
Then finally we proved {\tt cyclicquad} $\imp$ {\tt PropIII.7B}. 

Euclid has three propositions about a circle through three noncollinear points $ABC$.
Prop.~III.1 tells us how to find the center, if we know the circle exists--namely,
as the intersection point of perpendicular bisectors of $AB$ and $AC$. Prop~III.9
tells us that if any point $X$ is equidistant from $A$, $B$, and $C$, it must  be the center 
$M$ of the circle.  Prop.~IV.5 says that if all we are given is the three noncollinear points,
there is a circle through all three (which is presumed in III.1).  
Prop~IV.5 is needed to construct a circle around triangle
$ABC$, so that {\tt circlePasch} can be used to derive {\tt Pasch}.
We get by in III.1  and IV.5 without needing an axiom to force the figure into a plane, because
we just use the perpendicular to $AB$ at its midpoint that lies on the same side as $C$;
that exists by Prop.~I.11.  But in III.9,  we construct lines $ME$ and $XE$ and argue that 
both are perpendicular to $AB$ at $E$, and we want to conclude they are equal.  

Here is how they are applied to correct Euclid's proofs:
\begin{center}
\begin{tabular}{l l }
Proposition & Extra axiom used \\
\hline
{\tt Prop.III.01}&  none  \\
{\tt Prop.IV.05} &  none  \\
{\tt Prop.III.04} & {\tt twosides} \\
{\tt Prop.III.07B}&{\tt cyclicquad} \\
{\tt Prop.III.09} & {\tt twosides}
\end{tabular}
\end{center}

\section{Proposition III.9 and the uniqueness of perpendiculars}  
Proposition III.9  says that if point $X$ is equidistant from three points $ABC$ on a circle,
then $X$ is the center of that circle.  That is false in three-space, as Figure~\ref{figure:latitude}
clearly illustrates. Even if Euclid could prove that the point $X$ is on the perpendicular bisectors
of chords $AB$ and $BC$, that would still not prove it is the center.
 Therefore to prove III.9, we will have to use {\tt cyclicquad}, either
directly or through some planarity principle
derived from {\tt cyclicquad}.   We shall use {\tt twosides},  after discussing the proof a bit more.

Compare III.9  to Prop.~III.1, which tells how to find the 
center given $ABC$ on a circle,  and to Prop.~IV.5, which tells how to construct the circle,
given only points $ABC$.  In all these proofs,  the perpendicular bisectors of 
$AB$ and $BC$ are involved.  In III.9, we connect $X$ to the midpoints $E$ and $F$ of $AB$ and 
$BC$, creating congruent triangles $AXE$ and $BXE$,  so that $AEX$ and $BEX$ are right angles.
Let $M$ be the center of the circle.  Then similarly, $AEM$ and $BEM$ are right angles.  So 
$ME$ and $XE$ are both perpendicular to $AB$ at $E$.  Now we would like to say that $M$, $E$, and
$X$ are collinear.  
 But in three-space,  the perpendicular to $AB$ at $E$ is not unique, and 
 we lack a hypothesis that $X$ is in the plane of the circle.  If we can establish, using
 {\tt twosides}, the uniqueness of the perpendicular line to $AB$ at $E$, then the proof
 can be finished as Euclid wrote it.  So it comes down to the uniqueness of the erected
 perpendicular.

In Prop.~I.11, Euclid constructs an ``erected perpendicular'' to a line at a point $E$,
but does not prove its uniqueness, an issue discussed in the commentaries on I.11 and I.12 in Heath.
Of course, in three-space there are many perpendiculars to a line at a point $E$, but 
in formalizing Book~I, we proved the uniqueness of the erected perpendicular%
\footnote{See {\tt erectedperpendicularunique} in the formal proofs.}
 in the sense that
 if $GE$ and $FE$ are both perpendicular to 
$AB$ at $E$, and $G$ and $F$ are on the same side of $AB$, then $G$ is on the ray from $E$ through $F$;
in particular, the two perpendiculars are collinear.

From {\tt cyclicquad} we already
proved that a line has only two sides, in Theorem~\ref{theorem:twosides}.  As
an immediate consequence, we have the lemma we need for III.9:

\begin{lemma}[{\tt erectedperpendicularunique3}]  \label{lemma:erectedperpendicularunique3}
If $XE$ and $ME$ are both perpendicular to 
$AB$ at $E$,  and $X$ is not equal to $M$, then $E$ is collinear with $X$ and $M$.
\end{lemma}

\begin{proof}  If $X$ and $M$ are on the same side of $AB$, then
 by the same-side uniqueness discussed above,  $X$ is on the ray through $M$
 emanating from $X$.  Hence $X,M$, and $E$ are collinear.
 
If $X$ and $M$ are not on the same side of $AB$, then by Theorem~\ref{theorem:twosides}, $X$ and $M$ are 
on opposite sides of $AB$.  Let $Y$ be the reflection of $X$ in $E$, so 
$\B(X,E,Y)$ and $XE=YE$.  Then $Y$ is on the opposite side of $AB$ from $X$,
so it is on the same side of $AB$ as $M$, so again by same-side uniqueness, 
$Y$ is on the ray through $M$ emanating from $X$.  Then $Y,M,X$, and $E$ are 
all collinear.
\end{proof}

And with that lemma in hand, the proof of III.9 is easily completed.

\section{Prop.~III.10}
\begin{proposition}[III.10] \label{proposition:III.10} A circle does not cut a circle at more points than two.
\end{proposition}

\begin{remark} Euclid actually proves the proposition with {\em meet} in place of {\em cut},
which is just as well, as he has not defined {\em cut}.  
\end{remark}

\begin{proof}[Proof of Prop.~III.10] 
We suppose the reader has Euclid's proof and diagram at hand.   Then the two circles $ABC$ and $DEF$
are supposed to meet at $B$, $H$, and $G$, and we construct the midpoint $D$ of $BH$
and the midpoint $L$ of $BG$.  Now Euclid wants to erect perpendiculars to the chords $BH$
and $BG$ at $D$ and $L$.  But then, as Heath points out, he has no way to prove that these
perpendiculars meet.  Instead, we proceed as follows.
We just construct {\em any} perpendicular
to $BH$ at $D$, and any perpendicular to $BG$ at $L$, by Prop.~I.11.
We will show that these perpendiculars meet, and that they meet at the center of
each circle.

Let $K$ be the center of circle $ABC$.  We claim $K$ lies on the perpendicular to $BH$ at $D$.
If $K=D$ there is nothing to prove.  Otherwise, $KB = KH$ since both are radii,
$DB = DH$ since $D$ is the midpoint, and $KD$ is common, so by Prop.~I.8 the
angles $KDB$ and $KDH$ are equal, and hence right angles.  That is, $KD$ is also
perpendicular to $BH$ at $D$.  By Lemma~\ref{lemma:erectedperpendicularunique3},
$K$ is collinear with $D$ and any other point on the perpendicular we constructed;
that is, $K$ lies on that perpendicular.   This is exactly where Euclid's proof needs
planarity: in three-space, $KD$ and the constructed perpendicular could be
two different lines, both perpendicular to $BH$ at $D$.  In the same way, $K$ lies on
the perpendicular to $BG$ at $L$.  So the two perpendiculars meet at $K$.

The same argument, applied to the second circle, shows that its center $N$ also lies on
both perpendiculars.  The two perpendiculars are not the same line.  For suppose they were.
Then that line would contain $D$ and $L$, and $D \neq L$, since otherwise $H$ and $G$ would both lie on line $BD$ at
distance $BD$ from $D$ on the side opposite $B$, making $H = G$.  The points $B$, $D$, $L$ are
not collinear, since otherwise $B$, $H$, $G$ would be collinear, contradicting
Corollary~\ref{lemma:nothreeoncircle}.  Then triangle $BDL$ would have right angles at
$D$ and at $L$, contradicting Prop.~I.17.  Hence the two perpendiculars are distinct
lines, which meet in at most one point; since both $K$ and $N$ lie on both lines, $K = N$.
Thus the two circles have the same center, and they have the point $B$ in common, so by
Prop.~III.5 they have equal radii; that is, they are the same circle, contrary to hypothesis.
\end{proof}

\begin{remark}
We never needed the points $A$, $C$, $M$, $E$ where the perpendiculars meet the circle, nor
an appeal to {\tt cyclicquad} beyond what is already built into
Lemma~\ref{lemma:erectedperpendicularunique3}.  Euclid also gives a second proof of III.10, from
III.9: the center $N$ of the second circle is equidistant from $B$, $H$, and $G$, which lie on
the first circle, so by III.9 it is the center of the first circle, contrary to III.5.  Euclid
needs $N$ to be inside the first circle, because his III.9 requires that, and he does not justify it.  Our formal
III.9 (see Section~\ref{section:formal}) does not require the point to be inside the circle, so that proof
goes through as it stands, and it is shorter.
\end{remark}

\section{What is needed from Book~II} 
\label{section:BookII}
The culmination of Book~III is the construction of an equilateral pentagon.  The construction follows
easily once one has an isosceles triangle whose base angles are twice the apex angle.  That in turn
depends on Proposition~II.11, which provides the method of construction.  Therefore,  Prop.~II.11 has
to be formalized, in order to formalize Book~III.  That proposition mentions the notion of ``equal figures'',
which will thus also need to be formalized; and indeed we did formalize that notion when we formalized Book~I.
We here review the issues, in order to explain the further work needed to support Book~III.

In Euclid, {\em figure} is an undefined notion, meaning something like the modern word {\em region}.
But a region is the set of its points, while Euclid gave no evidence of thinking of figures as 
composed of their points.  The key notion was ``two figures are equal'',  and that notion was also 
undefined.  From a modern point of view it certainly implies that the two figures have equal areas,
but Euclid Books~I to IV never even mention the word {\em area};  when two figures are proved equal,
it is about cutting figures into pieces and re-assembling the pieces.  In formalizing Book~I, we
followed others in axiomatizing the notion {\em equal figures}.   Euclid did not axiomatize it
explicitly, but applied his ``common notions.''  
We then wrote separately on the subject of equal figures \cite{beeson2020};
there we showed that Euclid {\em could have}  defined the notion, instead of leaving it undefined.%
\footnote{
That would have required defining proportionality and similar triangles, which is done later in Euclid
using the theory of ``magnitudes.''   One of the points of \cite{beeson2020} is that 
Bernays and Kupper showed how Euclid could have done it using only methods from Book~I.}

Both the axiomatization we used for Book~I and the definition in \cite{beeson2020} apply only to 
triangles and quadrilaterals; but for Euclid, any polygon would be a figure, and a circle is a figure,
and a segment of a circle and a sector of a circle also count as figures;  treating {\em figure} in 
that generality is not needed to formalize anything in Books~I to IV.   As it turns out, the 
culminating results of 
Books~III and IV do depend on III.11, so Book~II cannot be ignored in formalizing Books~III and IV.
We build on the axiomatization used in formalizing Book~I, rather than on the radical rewrite proposed
in \cite{beeson2020},  as our aim is to keep the formalization close to Euclid.

What is needed (beyond Book~I) is the concept of  {\em two quadrilaterals taken together being
equal to a third quadrilateral}.  In modern notation we might write this  $X+Y=Z$, where 
$X$, $Y$, and $Z$ are quadrilaterals.  In our formalization, we define that relation as a predicate
of twelve variables;  informally omitting some commas, we write $TW(ABCD, abcd, PQRS)$ to 
mean that $ABCE$ together with $abcd$ is equal to $PQRS$, or even more informally, $ABCD + abcd = PQRS$.
After this definition, we proved the following lemmas.

{\tt parallelogramunique}: equal parallelograms on the same base, in the same angle and on the same side, coincide.

{\tt TWcommutative}: $TW(ABCD, abcd, PQRS)$ implies $TW(abcd, ABCD, PQRS)$. 

{\tt TWsubstitution} (equals added to equals). From $TW(ABCD, abcd, PQRS)$ and assuming that those three quadrilaterals
are equal respectively to
$EFGH$, $efgh$, and $pqrs$, it gives $TW(EFGH, efgh, pqrs)$.

{\tt PGsubtract}: (equals subtracted from equals, for a parallelogram cut by a parallel into two).
 If the wholes are equal figures and the first pieces are equal figures, then the second pieces are equal figures. 
The proof cuts off the first piece as two triangles, using {\tt cutoff2} twice. It gets the equal triangles from the first pieces by I.34 and {\tt halvesofequals}. No convexity hypotheses are needed.

{\tt TWcancel} : if $X + Y = Z$ and $X^\prime + Y^\prime = Z^\prime$, with $X=X^\prime$ and $Z =Z^\prime$, then $Y = Y^\prime$. 
It follows from {\tt PGsubtract}, even when the two parallelograms are of different shapes.

{\tt PGadd}: (equals added to equals, the mirror image of {\tt PGsubtract}.)
 If the corresponding pieces of two cut parallelograms are equal figures, so are the wholes.  
 
{\tt Prop45B}:  Euclid's I.45 construction, but applied to a given segment $FK$, in a given angle, on the side away from a given point $R$. 
It constructs a parallelogram $FKXY$ with angle $FKX$ equal to the given angle,  with $FKXY = ABCD$, and $X$ opposite $R$. The proof is the I.45 proof with the first triangle placed by I.44 instead of I.42B.

{\tt PGstac}: two parallelograms on a common side, with their bases in a straight line, form one parallelogram. 
It is the second half of the I.45 proof made into a lemma, because existence and regrouping both reuse it. 

{\tt TWexists}: any two convex quadrilaterals have a sum. The steps are:

\begin{itemize}
\item Apply $ABCD$ to segment $AB$, using {\tt 45B}.

\item Apply $abcd$ to the far side $GH$, in the angle adjacent to the supplement ({\tt 45B} again).

\item I.13 and I.14 show that the bases line up.
\end{itemize}

{\tt PGstack} makes the union a parallelogram, and that union is the witness for $TW$.

{\tt TWassociative}: If $X + Y = U$ and $U + Z = W$, then there is a $V$ with $Y + Z = V$ and $X + V = W$.  

{\tt rectanglesequal}: Two rectangles with corresponding sides equal are equal figures. 

With these lemmas proved, the formalization of II.5, II.6, and II.11 is straightforward.

\section{The rest of Books~III and~IV} 
After the surprises in the first ten propositions of Book~III,  we wondered whether there are
more surprises in the rest of Book~III and Book~IV, or whether those propositions would ``fall like dominoes''
to formalization.  We cannot discuss each proposition in detail, unless we want to write something
as long as Euclid.  Instead, we followed the following principle:  if we encountered a difficulty
in formalization,  we checked the commentaries in Heath.  If the difficulty was one that was 
well-known enough to be in Heath's commentaries,  we repaired the proof, without comment in this paper.
Thus we comment here only on difficulties that seem to have been unnoticed until now.

{\em Prop.~III.11-14}.  Euclid defined circles to {\em touch} if they meet without cutting.
He did not define {\em touch internally} or {\em touch externally}.  We
gave formal definitions and proved that circles that touch either touch externally or touch internally,
something that Euclid took implicitly in III.14.  Euclid's proof of III.14 uses the Pythagorean theorem,
I.48. But it contains unjustified steps, namely from equal squares to equal lines%
\footnote{That step was also omitted in I.48; we filled the gap formally with I.48B.} 
and taking equal
squares away from equal sums.  That is, he implicitly uses: 
two right triangles with equal hypotenuses and one pair of equal legs have equal third sides.
We provided a shorter, more direct proof.

{\em  Definitions of segment,  similar segments, and equal segments}.  Euclid defines a {\em segment}
to be the figure contained by a straight line and a circumference of a circle.  It seems that to Euclid,
a {\em figure} was something like what we mean by {\em region}, but differing in that we consider a region
to be composed of all its points, while there is no indication that Euclid thought a figure was composed
of points.  In formalizing Euclid, we could specify a segment by a circle $J$,  a chord $AC$, and a point $B$
on the ``circumference''  (arc, in modern terms) $AC$.  Or, since the center can be recovered from three 
points (III.25, or IV.5), and a circle is determined by its center and one point on it, we could just specify
a segment by three points $ABC$.  That is, each segment is part of a circle,  which can be recovered from the
three points.  Then two segments $ABC$ and $DEF$ can be defined to be {\em similar} if angle $ABC$ is equal
to angle $DEF$ (Def.~III.11).  By III.21, it does not matter which intermediate points $B$ and $E$ are chosen.  
Euclid does not define {\em equal segments}; in III.24 he shows segments to be equal by applying one to
the other and showing that they coincide, so we take equal segments to be congruent ones:  segments $ABC$
and $DEF$ are {\em equal} if the circles of which they are parts are equal (have equal radii, Def.~III.1),
the chords $AC$ and $DF$ are equal, and the segments are similar.  Similarity is needed to distinguish a
segment from the complementary segment on the same chord.

{\em Prop.~III.23.}  Given two segments $ABC$ and $ADC$ on the same side of the same chord $AC$,  by III.10
(two circles do not cut each other in more than two points)  one of the segments is inside the other, so 
taking the given point $B$ on $ABC$, $AB$ can be ``drawn through'' to meet the other segment in a point $D$;
here line-circle continuity is needed.  In our formalization,  one point would have to be chosen first to
specify the segment, then another constructed by line-circle continuity.   The failure to use two different
letters looks like a logical error,  but would be an error only if, as in our formalization, a segment has
to be specified by three points.  

At any rate, Euclid's failure to cite III.10 to prove that one segment is inside the other was noted in
Heath's commentaries, so does not rise to the bar mentioned for discussion here.  But Heath does not discuss
the next step:  for $AB$ produced to meet the other segment, $B$ must be inside the circle of which $ADC$ is
a part, and given only the segment $ABC$, we do not know that, which gives rise to complications.  We avoid
them by not using $A$ at all.  Let $M$ be the midpoint of $AC$;  then $M$ is inside the circle $J$ of which
$ABC$ is part, by III.2, so the ray from $M$ through $D$ meets $J$ in a point $K$ on the same side of $AC$
as $B$.  By III.21, angle $AKC$ equals angle $ABC$, and hence equals angle $ADC$.  If $D$ lies between $M$ 
and $K$, then $D$ is inside triangle $AKC$, so by I.21 angle $ADC$ is greater than angle $AKC$; if $K$ lies
between $M$ and $D$, then $K$ is inside triangle $ADC$ and the inequality is reversed.  Either way we have a
contradiction, so $D = K$ and $D$ lies on $J$:  the two segments are parts of the same circle.  The second
circle is never needed, and I.21 replaces Euclid's appeal to I.16.

{\em Prop.~III.25.} Euclid's enunciation is ``Given a segment of a circle, to
describe the complete circle of which it is a segment.'' The difficulty is the
one already met in III.1 (Section~\ref{section:III.1}): there Euclid is to find
the center of a given circle, although in the formalism a circle comes equipped
with its center. For Euclid ``given'' means drawn; a given segment is an arc on
the page, a curve one can intersect with lines, whose circle is not yet known.
His proof uses exactly that: he bisects the chord $AC$ at $D$, draws $DB$ at
right angles to $AC$, and takes $B$ where that perpendicular meets the arc.
In a first-order language whose only objects are points, with circles available
only through their centers and radii, there is no way to express a curve given
without its circle. If the segment comes with its circle, as it does in our
treatment of III.23 and III.24, then III.25 is trivial. If it is given only by
three points $A$, $B$, $C$, as Euclid's naming suggests, then the proposition
says that a circle can be passed through three noncollinear points. That is
IV.5, but Euclid's construction no longer works, because the point $B$ on the
perpendicular is not, in general, the third given point. We therefore do not
formalize III.25 separately; the existence of the circle is IV.5, and its
uniqueness is III.10.

{\em Angles more than two right angles}. 
Euclid's angles are less than two right angles: by Definition~I.8 the lines
containing an angle do not lie in a straight line. Nevertheless, in III.20--III.27,
Euclid and his commentators sometimes reason with an angle at the center equal to,
or greater than, two right angles.  This is first noted in Heath's
commentary on III.26.   Heath's fix for the right-angled case 
relies on III.20 holding for an angle of two right angles, a straight line, which a formalization 
with only proper angles cannot express.

Our formal proof of III.26 splits on the position of the center 
and gets the needed semicircle fact from (the first part of) III.31 instead.  That first part 
of III.31 says that the angle in a semicircle is a right angle.  Euclid proves it using only Book~I,
so we can easily prove it before III.26 and use it in the proof of III.26.  But the
issue comes up also in subsequent propositions, and we need the other parts of III.31 as well.
Our formalizations replace each such angle by
the supplementary angle at the circumference on the other arc, using III.22, or,
in III.21, which precedes III.22, Simson's argument. Where no replacement exists,
the statement itself is restricted. The places where this happens are listed in
Table~\ref{table:straightangles}.

\begin{table}[ht]
\caption{Angles of two right angles or more.}
\label{table:straightangles}
\begin{tabular}{|l|p{0.38\textwidth}|p{0.38\textwidth}|}
\hline
{\em Prop.} & {\em Where Euclid needs it} & {\em What the formal proof does} \\
\hline
III.21 & the angle in the lesser segment: halving would need an angle at the
center greater than two right angles
& III.21B: Simson's proof (III.22 is not yet available) \\
\hline
III.26 & the angle at the circumference is right or obtuse, so its double at the
center is two right angles or more (Heath: ``the two radii are in a straight line'')
& III.26B: cases on the position of the center; III.22 passes to the angle on the
other arc; III.31A for the case of a diameter \\
\hline
III.27 & the angle at the center standing on a circumference of a semicircle or more
& III.27A is stated only for circumferences less than a semicircle; III.27B, at the
circumference, holds for all, by III.22 \\
\hline
III.26 & ``the remaining circumferences are equal'' (used without proof)
& Lemma III.26C, by III.22 \\
\hline
III.30 & Euclid cites III.28, asserting without proof that each half is less than a semicircle
& the halves are equal by III.22 and I.5, without locating the center \\
\hline
III.31 & none; Euclid himself uses III.22 for the lesser segment
& III.31C follows Euclid \\
\hline
III.32 & none at the center; but Euclid's ``$ABF = ABD + DBF$'' needs $D$ inside the right angle
& Lemma III.32A (the circle lies on the center's side of the tangent); III.21 moves the angle
from the diameter's end to an arbitrary point of the segment \\
\hline
\end{tabular}
\end{table}  
One may wonder why Heath and his predecessors did not balk at ``straight angles'', since Euclid's
definition of {\em angle} clearly does not allow them.  In that connection we offer these observations:
I.13 says the adjacent angles ``make two right angles'', and I.32 that the angles of a triangle are ``equal to two right angles.''
 Definition~I.8 rules out a straight angle as a figure, two lines lying in a straight line. But ``two right angles'' as an amount 
 to be compared is everywhere in Book I. From there it is a small step to say the angle at the center ``is'' two right angles. That is the step Heath takes in III.26.
Book V treats angles as magnitudes, and VI.33 needs angles beyond two right angles. VI.33 says that in equal circles, angles at the center are proportional to the arcs. The proof takes arbitrary multiples of an angle at the center, which soon exceed two, and even four, right angles. Heath comments there that Euclid tacitly uses such angles. Once Euclid himself does that, commentators had little reason to balk at an angle of exactly two right angles in III.20.
For Heath's generation, angles were already amounts of rotation. By the 19th century, trigonometry and analytic geometry treated an angle as a rotation of any size. Def. I.8 read to them as a definition of the figure, not as a limit on the magnitude. The commentators were interested in whether Euclid's proofs covered all the cases; the definitions of the objects held their attention less.

{\em Prop.~III.33}.  Using IV.5 can greatly simplify the proof; and since we already had to prove IV.5
out of order, we might as well use it.  We thus replace Euclid's three figures (acute, right, obtuse) and the tangent construction via III.32
with one construction for all cases: copy two base angles of a triangle with the given apex
angle onto $AB$; Euclid's fifth postulate makes them meet; circumscribe by IV.5.  There is nothing to 
prevent formalizing Euclid's argument as given, but this is simpler.   

{\em Prop.~III.34}. Euclid's tangent at $B$ and III.32; the ray making the given angle with the
tangent must be shown to meet the circle again.  We used
 cases on the given angle: right (III.31A), acute (double it at the center; III.20D),
obtuse (the acute case for its supplement, then III.22).

{\em Prop.~IV.2}. Euclid does not prove that the lines drawn at the given angles to the tangent meet the circle again,
and that each third vertex lies in the alternate segment. We use
Lemma IV.2A (foot of the perpendicular from the center is inside the circle);
the order of the angles at $A$ (I.32) and crossbar give the segments.

{\em Circumscribed}.  Euclid says that a rectilineal figure is circumscribed about a circle when 
each side of the figure touches the circumference.   The sides of a figure are finite lines, so 
that means each side touches the circle at a point between its endpoints.  We used this meaning
of {\em circumscribed about a circle}  throughout Book~IV.  Then to prove the betweenness part,
we need the lemma {\tt footbetween},  that if the angles at $M$ and $L$ of triangle  $GML$ are acute, 
the foot of the perpendicular from $G$ lies between $M$ and $L$.  

{\tt hypotenuseleg}.   Euclid could have proved in Book~I that two right triangles with equal
hypotenuses and one pair of equal legs are congruent.   Now it is useful in proving IV.3 and IV.4,
so we proved it.

{\em Two tangents meet}. If $A$ and $B$ are on circle $J$ and not diametrically opposite, the tangents at $A$ and $B$
 meet at a point $M$ beyond the chord $AB$ from $K$, with $MA = MB$ and $KM$ bisecting angle $AKB$.  Of course this
 needs the parallel postulate.
 
{\em Prop.~IV.3}. 
 As mentioned above, the definition of {\em circumscribed} requires proving that the points of contact
of the circle and triangle are on the sides, i.e., between the vertices; that is, the circle touches
the sides of the triangle and not just the sides produced.   The difficulty of proving this accounts
for most of the difficulty of the formal proof, and does not seem to have been noticed by any commentator
up to and including Heath.  Probably the diagram made it seem too obvious to question.  
 
{\em Prop.~IV.4}.  We had to supply proofs that the bisectors meet inside the triangle and
 that the points of contact lie on the sides.  To do that we used {\tt crossbar} twice,
 and supplied new lemmas {\tt footbetween} and {\tt footonray}
(half angles are acute); at the third vertex,
{\tt hypotenuseleg} and I.13 exclude contact points at or beyond the vertex.

\section{Conclusion}
Euclid Book~I admits an interpretation in which circles are spheres in three-space and 
lines are lines in three-space.  When we discovered this in the course of formalizing
Book~I, it seemed that Euclid might have allowed this on purpose, since in later books
there is the three-dimensionality of the Platonic solids.  But Book~III no longer supports
that interpretation, and a new axiom is needed to support Book~III  by saying what Euclid 
meant by ``circles are planar figures''.  Euclid's Prop.~III.7 is actually the same as 
Tarski's dimension axiom for dimension 2; since in our formalization we try to preserve
Euclid's proofs,  we do not just take that proposition for the new axiom, but instead 
a more ``fundamental'' axiom, such as that diagonals of a quadrilateral inscribed in 
a circle must cross, or a version of Pasch's axiom for inscribed triangles and chords
of a circle.  The failure of the proof of Prop.~III.4  for dimensional reasons seems not
to have been noticed before (at least, there is no comment in Heath about it), so we have
rectified a flaw in Euclid that went unnoticed for 2300 years.

\section*{Appendix 1: Euclid's Postulate 5 Revisited}
In our formalization of Book~I, we replaced Euclid's Postulate~5 by a points-only version,
so that the axiom might be directly expressed in the primitive language, without the defined
concept of angle.  That turned out well, in the sense that the points-only version was
easy to use, i.e., directly applicable when needed.  It also avoided the need to 
formalize properties of angles that Euclid took for granted.  Now,  some years after
the original formalization, we will check that those properties of angles {\em can} be
formalized, and  we will prove Euclid's original version of the parallel postulate
in the system we used to formalize Book~I.%
\footnote{This exercise has at least three points:  One, it confirms that our 
formalization can indeed capture the Euclidean treatment of angles; two,
after it is formalized,   it is available for direct use in the
formalization of Book~III; and three, it has a certain beauty of its own, in 
the subtle relations between the diagram and the formalization, which are literally
``more complex than meets the eye.''
}

\begin{figure}[ht]
\caption{Euclid's version of the parallel postulate}
\label{figure:originalEuclidStatement}
\center{
\includegraphics[width=0.7\textwidth]{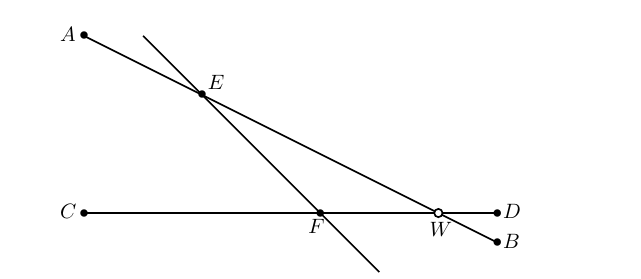}}
\end{figure}

The statement of Euclid's postulate is illustrated in 
Figure~\ref{figure:originalEuclidStatement}.  The hypothesis is that 
angle $EFD$ and angle $FEB$ make together less than two right angles.
The conclusion is that $AB$ meets $CD$, as the open circle at $W$ indicates.
The conclusion further specifies that $W$ is on same side of $EF$ as the 
angles $EFD$ and $FEB$.
Notice that nothing in the figure relates the hypothesis to the conclusion,
which perhaps befits a postulate; but also the concept ``on the same side''
is never defined in Euclid, even for points, let alone for angles.  The 
concept of two angles ``making together less than two right angles'' is 
also problematic.  Euclid did not measure angles by numbers that could be added;
and he did not define addition of angles or ``make together.''%
\footnote{When he swaps angles for equal ones inside a ``together'' statement, as in I.13, I.29 and I.32, 
the justification is Common Notion 2 (``if equals be added to equals, the wholes are equal'').  So he
{\em did} think about adding angles in that sense. 
}

\begin{figure}[ht]
\caption{Euclid~5.  Transversal $EF$ of lines $AB$ and $CD$ makes the interior angles on one side less than 
two right angles, as witnessed by $a$. The shaded triangles are assumed congruent. Then $AB$ 
meets $CD$ as indicated by the open circle at $W$.}
\label{figure:PointsOnlyParallel}
\center{
\includegraphics[width=0.8\textwidth]{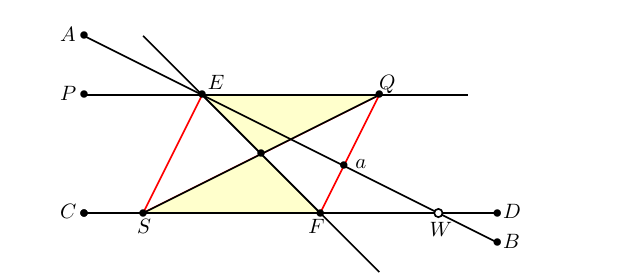}}
\end{figure}

Figure~\ref{figure:PointsOnlyParallel} presents the points-only version of the parallel postulate that we used 
in formalizing Book~I. 

If we are to formalize Euclid's version of the parallel postulate, these issues
must be addressed.  We did formalize ``angle sum'', in the sense that 
``angles $CEF$ and $EFD$ together are equal to angle $PQR$.''
Formally
that is $AS(CEF,EFD,PQR)$, which is short for 
$$AS(C,E,F,E,F,D,P,Q,R).$$  
Then the concept
``$CEF$ and $EFD$ together make less than two right angles''   is expressed in 
our system just by saying that ``$CEF$ and $EFD$ together make some angle.''  
When we start to use these concepts, we soon see the need for
 a lemma that Euclid never saw the need to state:  if $ABC$ and $DEF$
are together less than two right angles,  and $ABC$ and $UVW$ are together equal to  two right angles,
then $DEF$ is less than $UVW$.  Formally that becomes the following. 

\begin{lemma} \label{lemma:fivehelper}
If $AS(ABC,DEF,PQR)$ (that is, $ABC, DEF$ together are equal to $PQR$), 
and $RT(ABC,UVW)$ (that is, $ABC, UVW$ together are equal to two right angles), 
then $DEF < UVW$.
\end{lemma}

\begin{proof}  By definition of $AS(ABC,DEF,PQR)$, there is a point $X$ 
on segment $PR$ with angle $ABC$ equal to angle $PQX$ and angle $DEF$ equal to 
angle $XQR$.  Unfolding the two angle equalities by the definition of {\tt EA}, 
we obtain points $a$ on ray $QP$, $c$ on ray $QX$, and $d$ on ray $QX$, $f$ on 
ray $QR$, witnessing the congruences with the corresponding configurations at 
vertex $B$ and vertex $E$ respectively.

Let $S$ be the point past $Q$ on the line $PQ$ extended, obtained by extending 
$PQ$ by length $PQ$.  Thus $\B(S,Q,P)$ (equivalently $\B(P,Q,S)$).

Now non-collinearity becomes an issue.  We have to prove that
 $R$ does not lie on line $PQ$.  As explained above, we intend
 to omit inferences about non-collinearity from this exposition,
so we take that conclusion for granted, preparing the way for Pasch.
We apply inner Pasch to the configuration with $A = S$, $B = R$, $C = P$, 
$P_{\rm axiom} = Q$, $Q_{\rm axiom} = X$.  The required betweennesses 
$\B(S,Q,P)$ and $\B(R,X,P)$ are at hand.
 Inner Pasch yields a point $Y$ with $\B(S,Y,X)$ 
and $\B(R,Y,Q)$.

The segment $SY X$ — with $S$ on one side of angle $dQS$, $X$ on the other 
side (ray $Qd$), and $Y$ between them — provides the witness for angle 
$dQR < $ angle $dQS$.  Specifically, since $Y$ lies on segment $RQ$ (so ray 
$QY = $ ray $QR$), the sub-angle $dQY$ equals angle $dQR$; and $Y$ lies 
inside segment $SX$ which connects the two rays of angle $dQS$.  This is 
exactly the configuration the predicate {\tt AO} requires.

Since $d$ lies on ray $QX$, angle $DEF = $ angle $XQR = $ angle $dQR$ (the 
last step using {\tt equalangleshelper}).  Hence angle $DEF < $ angle $dQS$.

It remains to show that angle $dQS$ equals angle $UVW$.  Both are 
supplements of angle $ABC$: the hypothesis $RT(ABC,UVW)$ says angle $UVW$ 
is a supplement of angle $ABC$, while at vertex $Q$, angle $PQX$ equals 
angle $ABC$ (by $EA(ABC,PQX)$) and angle $dQS$ is its supplement (since 
$d$ is on ray $QX$ and $\B(P,Q,S)$).  Extending $AB$ past $B$ to a new 
point $L$ (so that $\B(A,B,L)$), the angle $CBL$ at vertex $B$ is a 
supplement of angle $ABC$.  Two applications of the {\tt supplements} 
lemma — once relating $dQS$ to $CBL$ via the equal angles $PQX$ and $ABC$, 
once relating $CBL$ to $KHI$ via the equal angles $ABC$ and $GHJ$ (where 
$G, H, I, J, K$ come from the {\tt RTABCUVW} unfolding) — give angle 
$dQS = $ angle $CBL$ and angle $CBL = $ angle $KHI$.  Since angle 
$UVW = $ angle $KHI$ by the same {\tt RT} unfolding, transitivity yields 
angle $dQS = $ angle $UVW$.

Therefore $DEF < UVW$, which proves the lemma. 
\end{proof}

With that preliminary in place, we can state and prove Euclid's original form of the 
parallel postulate.
\begin{theorem}[Euclid's original Postulate~5] \label{theorem:EuclidOriginal}
Let $ \B(A,E,B)$ and $\B(C,F,D)$, with $A$ and $D$ on opposite sides of $EF$.
Suppose $BEF$ and $EFD$ together make less than two right angles; formally 
that means there exists $XYZ$ such that $BEF$ and $EFD$ are together equal to $XYZ$.
Then there exists $W$ such that $\B(A,E,W)$ and $ \B(C,F,W)$.
\end{theorem}
\begin{proof}
\begin{figure}[ht]
\caption{Proving Euclid's version of the parallel postulate}
\label{figure:originalEuclid}
\center{
\includegraphics[width=0.8\textwidth]{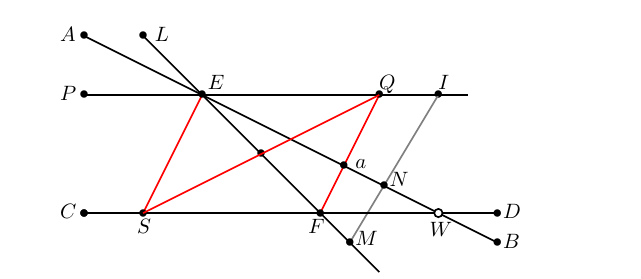}}
\end{figure}

1. By I.31, construct $PQ$ through $E$ parallel to $CD$,
with $\B(P,E,Q)$.  To verify the hypotheses, we need $NC(E,F,D)$, that is,
$E$, $F$, and $D$ are non-collinear, which we get
from the opposite-sides hypothesis of the theorem.%
\footnote{In almost every proof in formalized Euclid, non-collinearity of the 
points involved occupies half the proof.  Euclid takes non-collinearity from
the diagram and never mentions it.  In this case we also get $NC(C,D,E)$ by
{\tt collinear4} and {\tt NCorder}; then  I.31 also gives us a point $J$ where $PD$ crosses $EF$.
After some twenty lines of collinearity arguments, we get $NC(E,F,P)$.
}

2. Extend $FE$ to a point $L$ with $\B(L,E,F)$.  Now we can apply I.29.  The result is that
 $QEF$ and $EFD$ are together two right angles.  That is 
 $ RT(QEF,EFD)$.

3. $BEF$ and $EFD$ are together less than two right angles, by hypothesis.
That means $BEF$ and $EFD$ are together equal to $UVW$ for some angle $UVW$: $AS(BEF,EFD,UVW)$.

4.  Then $FEB < FEQ$, by 3 and Lemma~\ref{lemma:fivehelper}. 

5. By the definition of angle order, there is a line $INM$ with $I$ on ray $EQ$ and $M$ on ray $EF$
and $\B(I,N,M)$ and $N$ on ray $EB$. 

6.  By the crossbar theorem,
there is some $a$ on ray $EB$ with $\B(F,a,Q)$,

7.  extend  $DF$ to $S$ with $SF = EQ$.    

8. Then $SFQE$ has $EQ || SF$, since $PQ || CD$.  

9. $A$ and $S$ are on the same side of $EF$, as are $D$ and $Q$.
Therefore $S$ and $Q$ are on opposite sides of $EF$.  

10. Then by Lemma~\ref{lemma:PGhelper}, the diagonals of $SFQE$ meet.

11. Then by Prop.~33,  $SFQE$ is a parallelogram, having two sides parallel and the other two equal.

12.  Then the diagonals of $SFQE$ bisect each other, since the diagonals of any parallelogram bisect each other.

13. Now the points-only version of Euclid's parallel postulate, shown in Figure~\ref{figure:PointsOnlyParallel},
 applies to construct $W$.
\end{proof}

\section*{Appendix 2: Proposition IV.5: the circumscribed circle}
The division between Book~III and 
Book~IV is that Book~III is about the properties of circles, and Book~IV is about the 
construction of circles or the application of circles, as in circumscription or inscription.
That principle explains why  III.1 and IV.5 are so far apart: 
III.1 tells us how to find the center of a circle passing through
three points, while  IV.5 tells us how to {\em construct} a circle passing through
three given noncollinear points $ABC$.   Our approach to Euclid requires
proving the existence of circles near the beginning of Book~III.  That is 
because we need to establish the properties related to {\em planarity}, before
reaching III.7,  which is Tarski's dimension-2 axiom.  The only tool we have for that
is Euclid's use of the words {\em planar figure} in defining {\em circle}.   We have
expressed that in the axiom {\tt cyclicquad}. Obviously, to use that axiom we will have
to construct some circles.  Thus, putting IV.5 before Book~III has been seriously begun violates Euclid's order, but it is
logically necessary.%
\footnote{Curiously, the proof of IV.5 does not require any planarity axiom:  it works just as well
for any three noncollinear points, by constructing the center in the plane containing those three points.
}

\begin{figure}[ht]
\caption{Proposition IV.5, the circumscribed circle.}
\label{figure:IV.5Euclid}
\includegraphics[width=0.5\textwidth]{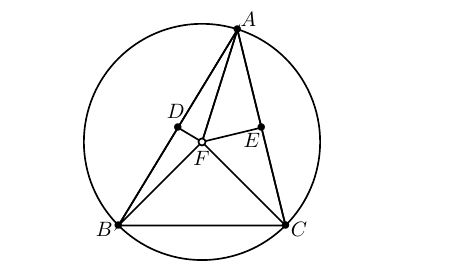}
\end{figure}

Euclid's figure is shown in Figure~\ref{figure:IV.5Euclid}.
Perpendicular bisectors are erected from the sides of the triangle, and where they meet is
the center of the circle.  That it {\em is} a circle is shown by the congruent triangles in the figure.

 Euclid's proof of IV.5 is 
inadequate, in that it does not address the question of why the perpendicular 
bisectors of chords should meet at all.  That was pointed out long ago, as the 
commentary in Heath makes clear.  The suggested correction is to use this fact:
perpendiculars to parallel lines are parallel.  That is, if the bisectors of chords
do not meet, then they are parallel, so the chords themselves, which are perpendicular
to the bisectors, must also be parallel; but they meet at the vertices of the triangle.
The problem with this ``correction'' is that it is not provable without some axiom
guaranteeing the lines are coplanar.  It is not ``an easy corollary of I.28''  as 
Heath's commentary says.%
\footnote{We do (of course) need, at least indirectly, the parallel 
postulate, since the proposition fails in non-Euclidean geometry.   That was also 
noticed long ago, but the commentators thought that problem would be cured by using
the proposition that lines perpendicular to parallel lines are parallel. 
}

\begin{proposition}[Prop.~IV.5]\label{proposition:IV.5} Let $ABC$ be three noncollinear points.
Then there is a circle containing $ABC$, whose center $F$ lies on 
perpendicular bisectors of each side of $ABC$.
\end{proposition}

\begin{proof}  
Let $AQ$ be the bisector of angle $A$. Each of the two angles made 
by $AQ$ at $A$ is less than a right angle, since together they make angle $A$,
which is less than two right angles.%
\footnote{Formally, together making less than two right angles is defined to be
together making {\em some} angle. Every angle is less than two right angles.}
 Construct the perpendicular bisector
to $AB$ on the same side of $AB$ as $Q$, and construct the perpendicular 
bisector to $AC$ on the same side of $AC$ as $Q$.  Now we consider 
$AB$ as a transversal of the two lines, $AQ$ and the perpendicular bisector of $AB$.
One of the angles on the $C$ side is a right angle, and the other less than a right angle.
Together they make less than two right angles.%
\footnote{Euclid would justify that by Common Notion~2; formally it is a few steps
of unwinding the definitions.}  Then we can apply
 Euclid's parallel postulate to conclude that the perpendicular bisector meets $AQ$.%
\footnote{Euclid's postulate also requires the two angles to lie on the same side of 
the transversal; formally (Theorem~\ref{theorem:EuclidOriginal}), a point of one line
beyond the transversal and a point of the other line must lie on opposite sides of it.
Here that holds by plane separation, because the perpendicular bisector was erected on 
the same side of $AB$ as $Q$.  In the application below, with transversal $AQ$, it holds 
because the midpoints of $AB$ and $AC$ lie on opposite sides of the angle bisector $AQ$.}
 Similarly, the perpendicular bisector of $AC$ meets $AQ$, as shown 
 in Figure~\ref{figure:WarsawA}.

\begin{figure}[ht]
\caption{$AQ$ bisects angle $A$ and the perpendicular bisectors meet $AQ$.}
\label{figure:WarsawA}
\includegraphics[width=0.5\textwidth]{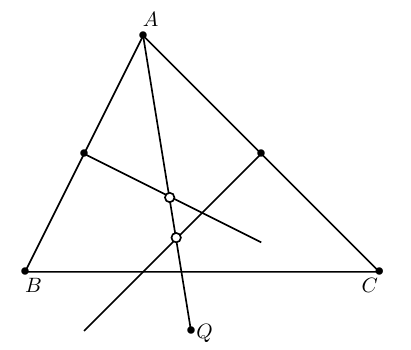}
\end{figure}

If those meeting points are equal, we are done, so we may assume
the meeting points are distinct. Then $AQ$ is a transversal of the perpendicular bisectors.
Let $\alpha$ and $\beta$ be the angles labeled in Figure~\ref{figure:WarsawB}.  
Then $\alpha$ is less than a right angle,  as the blue triangle is right; and 
$\beta $ is less than a right angle,  as the yellow triangle is right.  

Now $\alpha$ and $\beta$ are 
interior angles on the same side of the transversal $AQ$, and
are together less than  two right angles.
Therefore the bisectors meet at $F$ as desired, by Euclid's parallel postulate.

\begin{figure}[ht]
\caption{$\alpha < \tfrac \pi 2$ and $\beta < \tfrac \pi 2$, so the
perpendicular bisectors meet.}
\label{figure:WarsawB}
\includegraphics[width=0.5\textwidth]{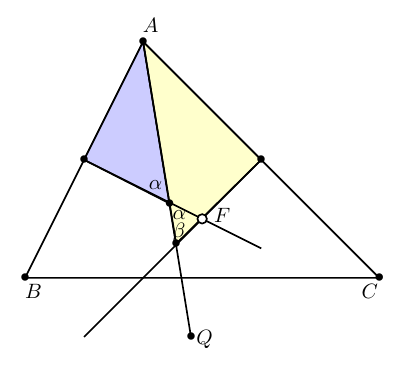}
\end{figure}

Then the proof can be finished by the proof in Book~III, as shown 
in Figure~\ref{figure:WarsawC}.

\begin{figure}[ht]
\caption{Proposition IV.5, the circumscribed circle, Euclid's finish.}
\label{figure:WarsawC}
\includegraphics[width=0.5\textwidth]{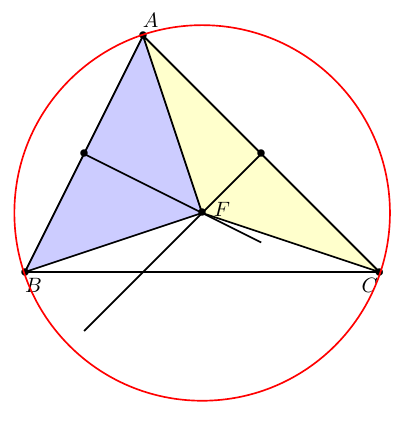}
\end{figure}

\end{proof}

\begin{remark} It is also possible to correct Prop.~IV.5 in a different way, by showing that 
perpendicular bisectors can be constructed that meet the other side of triangle $ABC$.  Then
those meeting points might be above or below the midpoint of the other side, giving rise to 
four cases, which can be handled by inner Pasch or Euclid's parallel postulate.  The details
are considerably longer than the proof given here.

\end{remark}

\section*{Appendix 3: The formal proofs}
\label{section:formal}
The formal proofs are at \url{https://github.com/mjbeeson/EuclidProofs}, together with
the formal statements of all axioms, definitions and theorems (in {\tt Axioms.php}) and
the proof checker {\tt CheckProofs.php}, which accepts all 409 proofs there, those of 
Book~I as well as those of this paper.  Table~\ref{table:formal} lists the results of this
paper with the names of their formal counterparts; the label of each result in the source
of this paper is its formal name.  The proof of a proposition is in the file 
{\tt Prop}{\em name}{\tt .prf} (for example {\tt PropIII.04.prf}), and the proof of a lemma 
in {\em name}{\tt .prf}.  Helper lemmas used only inside other proofs are not listed.
The order of the table is the order in which the propositions are proved, so each 
proposition depends only on propositions listed above it.  In some cases the order
differs from Euclid.

\noindent\refstepcounter{table}\label{table:formal}%
\begin{center}
{ Table~\thetable.  Results of this paper and their formal proofs.}
\begin{longtable}{>{\raggedright\arraybackslash}p{0.46\textwidth}>{\raggedright\arraybackslash}p{0.46\textwidth}}
{\em Result} & {\em Formal name} \\
\hline
\endhead
Lemma~\ref{lemma:fivehelper} & {\tt fivehelper} \\
Lemma~\ref{lemma:PGhelper} & {\tt PGhelper} \\
Theorem~\ref{theorem:EuclidOriginal} & {\tt EuclidOriginal} \\
Postulate~\ref{postulate:cyclicquad} & {\tt cyclicquad} (a postulate) \\
Props.~II.5, II.6, II.11 & {\tt II.5}, {\tt II.6}, {\tt II.11} \\
Prop.~III.1, as restated in the text & {\tt III.01} \\
Prop.~III.2, and III.3 in two parts & {\tt III.02}, {\tt III.03A}, {\tt III.03B} \\
Corollary~\ref{lemma:nothreeoncircle} & {\tt nothreeoncircle} \\
The converse of III.2 & {\tt III.02converse} \\
Lemma~\ref{lemma:circlePasch} & {\tt circlePasch} \\
Prop.~III.5 (includes III.6) & {\tt III.05} \\
Prop.~III.7A & {\tt III.07A} \\
Prop.~III.7, last part & {\tt III.07C} \\
Lemma~\ref{lemma:III.07Bhelper} & {\tt III.07Bhelper} \\
Lemma~\ref{lemma:degenerate} & {\tt degenerate} \\
Prop.~\ref{proposition:III.07B} (Prop.~III.7B) & {\tt III.07B} \\
Prop.~III.8, in three parts & {\tt III.08A}, {\tt III.08B}, {\tt III.08C} \\
Lemmas on acute angles & {\tt halfangleisacute}, {\tt anglesofrightareacute}, {\tt acuteplusright}, {\tt acuteplusacute} \\
Prop.~\ref{proposition:IV.5} (Prop.~IV.5) & {\tt IV.5} \\
Lemma~\ref{lemma:circlepaschimpliespasch} & {\tt Pasch} ({\tt circlePasch} and IV.5 imply
Pasch)\footnote{The other direction of Lemma~\ref{lemma:circlepaschimpliespasch} is immediate,
and also follows from the cycle of implications in Section~\ref{section:planarity}.} \\
Theorem~\ref{theorem:twosides} & {\tt twosides} \\
Prop.~\ref{theorem:III.04} (Prop.~III.4) & {\tt III.04} \\
Lemma~\ref{lemma:twosidescq} & {\tt twosidescq} \\
The crossbar theorem used for Theorem~\ref{theorem:fourcoplanar} & {\tt insidecrossbar} \\
Theorem~\ref{theorem:fourcoplanar} & {\tt fourcoplanar} \\
Lemma~\ref{lemma:erectedperpendicularunique3} & {\tt erectedperpendicularunique3} \\
Props.~III.9--III.12 & {\tt III.09}, {\tt III.10}, {\tt III.11}, {\tt III.12} \\
Prop.~III.13 (external, internal, either) & {\tt III.13A}, {\tt III.13B}, {\tt III.13C}, {\tt III.13} \\
Prop.~III.14, in two parts & {\tt III.14A}, {\tt III.14B} \\
Prop.~III.15, in two parts & {\tt III.15A}, {\tt III.15B} \\
Prop.~III.16, and its porism & {\tt III.16A}, {\tt III.16B}, {\tt III.16C} \\
Props.~III.17--III.19 & {\tt III.17}, {\tt III.18}, {\tt III.19} \\
Lemmas on adding, doubling and halving angles &
  {\tt crossbar4}, {\tt sumofequalsisdouble}, {\tt doublesum}, {\tt doublesum2},
  {\tt angleaddition2}, {\tt anglesumrespectscongruence}, {\tt anglesumNC},
  {\tt anglesumcommutative}, {\tt anglesumassociative}, {\tt anglesumassociative2},
  {\tt anglesumassociative3}, {\tt anglebisectorunique}, {\tt sumsofdoubles} \\
Lemmas on isosceles triangles & {\tt insideisosceles}, {\tt outsideisosceles} \\
Prop.~III.20 (center inside, outside, on a side), and angle subtraction & {\tt III.20A}, {\tt anglesubtraction}, {\tt III.20B}, {\tt III.20C}, {\tt III.20} \\
III.20 as used in III.21 & {\tt III.20D} \\
Prop.~III.21 (Euclid's case, omitted case) & {\tt III.21A}, {\tt III.21B}, {\tt III.21} \\
Props.~III.22, III.23 & {\tt III.22}, {\tt III.23} \\
Prop.~III.24 (center on either side) & {\tt III.24A}, {\tt III.24B}, {\tt III.24} \\
Prop.~III.25 & not needed: a segment is given with its circle \\
Prop.~III.31, in three parts (needed for III.26) & {\tt III.31A}, {\tt III.31B}, {\tt III.31C} \\
Prop.~III.26, and remainders of equal circumferences & {\tt III.26A}, {\tt III.26B}, {\tt III.26C} \\
Prop.~III.27 & {\tt III.27A}, {\tt III.27B} \\
Prop.~III.28, with the omitted diameter case & {\tt III.28A}, {\tt III.28B}, {\tt III.28C} \\
Prop.~III.29, and its converse for angles at the circumference & {\tt III.29}, {\tt III.29A} \\
Prop.~III.30 & {\tt III.30} \\
Prop.~III.32, and the circle lies on one side of a tangent & {\tt III.32A}, {\tt III.32} \\
Props.~III.33, III.34 & {\tt III.33}, {\tt III.34} \\
Prop.~III.35, with lemmas & {\tt III.35A}, {\tt III.35B}, {\tt III.35C}, {\tt III.35} \\
Prop.~III.36, with lemma; III.37 & {\tt III.36A}, {\tt III.36}, {\tt III.37} \\
Lemmas on right triangles and feet of perpendiculars & {\tt hypotenuseleg}, {\tt footonray}, {\tt footbetween} \\
Props.~IV.1--IV.4, with lemmas & {\tt IV.1}, {\tt IV.2A}, {\tt IV.2}, {\tt IV.3A}, {\tt IV.3}, {\tt IV.4} \\
Props.~IV.6--IV.11 & {\tt IV.6}, {\tt IV.7}, {\tt IV.8}, {\tt IV.9}, {\tt IV.10}, {\tt IV.11} \\
Props.~IV.12--IV.15, with lemmas & {\tt IV.12A}, {\tt IV.12}, {\tt IV.13A}, {\tt IV.13}, {\tt IV.14}, {\tt IV.15} \\
A lemma on angle sums & {\tt lessanglesum} \\
Prop.~IV.16, what Euclid's proof establishes & {\tt IV.16A} \\
\end{longtable}
\end{center}

\section*{Appendix 4:Remarks on the Formalization}
The 409 formal proofs accepted by {\tt CheckProofs.php} contain 37{,}975 lines,
not counting blank lines and comments; about 27{,}200 of these lines cite a reason
(a lemma, proposition, definition, axiom, postulate, reductio, or case split).
Table~\ref{table:size} divides them between Book~I and the rest.

\begin{center}
\noindent\refstepcounter{table}\label{table:size}%
{ Table~\thetable.  Size of the formal proofs.}

\begin{tabular}{lrr}
{\em Part} & {\em Proofs} & {\em Lines} \\
\hline
Book~I and its lemmas & 243 & 17{,}396 \\
Books~II--IV and their lemmas & 166 & 20{,}579 \\
\hline
Total & 409 & 37{,}975 \\
\end{tabular}
\end{center}

\medskip
\noindent
The proofs for Books~II--IV average about 124 lines each, against about 72 for
Book~I.  The separate Equal Figures project in the same repository has about
21{,}200 further lines, not counted here.

The {\em de Bruijn factor} of a formalization is the ratio of the size of the formal
proofs to the size of the informal text they formalize, both compressed with gzip
\cite{wiedijk2000}.  For the informal text we used Heath's translation, statements and
proofs only, without his commentary, as given in the Perseus Digital Library: all of
Book~I, Props.~II.5, II.6 and II.11, Book~III except III.25, and Book~IV.

\begin{table}[ht]
\caption{The de~Bruijn factor of the formal proofs (sizes after gzip compression)}
\label{table:deBruijn}
\begin{tabular}{lrrr}
Part & Formal proofs & Heath's text & Factor \\
\hline
Book~I and its lemmas & 77 KB & 10.5 KB & 7.4 \\
Books~II--IV and their lemmas & 98 KB & 15.4 KB & 6.4 \\
\hline
Total & 175 KB & 25.1 KB & 7.0 \\
\end{tabular}
\end{table}

Wiedijk found factors of about 4 for the formalizations he measured.  Ours is higher;
our formalization requires a lot of steps about collinearity and non-collinearity,
which are not present in Euclid; perhaps that is the reason.

{\em Exporting to Lean}.   In \cite{beeson2019}, the formal proofs as checked by 
our own proof-checker were exported to HOL-Light and to Coq.  In 2026, Lean
is the proof-checker of the year,  so this time we exported all the proofs to 
Lean format, by means of a script written by Claude.  This script produced
409 Lean files, one for each proof, and they checked.  
These proofs can 
be found at \cite{EuclidLean}.   The Lean proofs are more than twice as 
long as our proofs, producing a de~Bruijn factor of about 19; thus the de~Bruijn
factor is not only about the proofs themselves, but also about the details of the 
checker.

\section*{Use of AI}
We used Claude (Anthropic) for the construction of formal proofs  based on
Euclid's text, lemmas written by hand,  and discussions with the author.  The text of 
the paper is human-written, except for the tables.  The Book~I
formal proofs and the first ten Book~III formal proofs were all written by hand, 
before AI came of age.  The diagrams were made without AI.

\bibliographystyle{plain-annote}  
%\bibliography{../geometry}

\end{document}